\documentclass[10pt,a4paper]{amsart}
\usepackage[T1]{fontenc}
\usepackage{lmodern,mathtools,amssymb,mathrsfs}
\usepackage{tikz}
\usepackage{geometry}
\usepackage[hidelinks]{hyperref}

\usetikzlibrary{arrows.meta,calc}

\numberwithin{equation}{section}

\newtheorem{theorem}{Theorem}[section]
\newtheorem{proposition}[theorem]{Proposition}
\newtheorem{lemma}[theorem]{Lemma}
\newtheorem{corollary}[theorem]{Corollary}
\theoremstyle{definition}
\newtheorem{definition}[theorem]{Definition}
\newtheorem{example}[theorem]{Example}
\newtheorem{remark}[theorem]{Remark}
\newcommand{\R}{\mathbb R}
\newcommand{\Z}{\mathbb Z}
\newcommand{\Sone}{\mathbb S^1}
\newcommand{\SO}{\mathrm{SO}}
\newcommand{\SBV}{\mathrm{SBV}}
\newcommand{\BV}{\mathrm{BV}}
\newcommand{\HH}{\mathcal H}
\newcommand{\F}{\mathcal F}
\newcommand{\A}{\mathcal A}
\newcommand{\M}{\mathcal M}
\newcommand{\Dk}{\mathbb D}
\newcommand{\E}{\mathbb E}
\newcommand{\dist}{\operatorname{dist}}
\newcommand{\Per}{\operatorname{Per}}
\newcommand{\tr}{\operatorname{Tr}}
\newcommand{\dd}{\,\mathrm d}
\newcommand{\e}{\mathrm e}
\newcommand{\1}{\mathbf 1}
\newcommand{\thm}{\theta_m}
\title{Isotropic grain boundary energies}
\author{Emanuele Spadaro}
\address{Dipartimento di Matematica, Sapienza Universit\`a di Roma, Italy}
\email{emanuele.spadaro@uniroma1.it}

\begin{document}

\begin{abstract}
We study isotropic interfacial energies for planar polycrystals with orientation space $X_m=\SO(2)/C_m$, where $C_m$ is the rotational symmetry group of the crystal.
For strictly concave tensions, every minimizer with an exterior datum with finitely many values is a Caccioppoli partition, uses only the prescribed orientations and has no enclosed grains. 
Furthermore we prove that strictly Hilbertian tensions
allow only triple junctions and we compare three Read--Shockley tensions with identical small-angle asymptotics: one allows only triple junctions, while the other two can have stable quadruple junctions.
\end{abstract}
\maketitle

\section{Introduction}
In this paper we study isotropic interfacial energy for planar polycrystals. These configurations are
described by orientation fields which are constant in each grain. If the lattice is invariant under the group $C_m$ generated by the rotation of angle $2\pi/m$, two rotations differing by an element of $C_m$ describe the same crystal and produce no grain boundary. One is then led to consider the quotient
\[
 X_m=\SO(2)/C_m,\qquad m\ge1 .
\]
The \emph{misorientation} of two orientations $a,b\in X_m$ is their angular distance $d_m(a,b)\in[0,\pi/m]$ in the quotient. 

The orientation fields we consider are \emph{microrotations}: maps $u:D\to X_m$ of bounded variation whose derivative is concentrated on the jump set $J_u$ (see Section~\ref{subsec:micro}). To a microrotation we associate the \emph{isotropic} interfacial energies
\begin{equation}\label{eq:intro}
 \F(u;D)=\int_{J_u\cap D} G\bigl(d_m(u^-,u^+)\bigr)\dd\HH^1 ,
\end{equation}
where $u^\pm$ are the traces of $u$ on the two sides of $J_u$ and the surface tension $G:[0,\pi/m]\to[0,\infty)$ depends on the misorientation only, and not on the inclination of the boundary. The orientations are prescribed outside a domain $\Omega\Subset D$; there are no constraints on the volumes of the grains.

The classical Read--Shockley law \cite{RS} predicts that the energy per unit length of a small-angle grain boundary is of order $\theta\log(1/\theta)$, where $\theta$ is the misorientation. In particular the energy per unit angle diverges as the angle tends to zero, and the tension is concave near the origin. Concavity suggests that an orientation mismatch should not be resolved by a succession of boundaries of smaller and smaller angle, and that a single boundary is preferable. Our aim is to understand to what extent this is true for general microrotations, and what the minimizers look like.


\subsection*{Reduction to finite Caccioppoli partitions}
A microrotation may have infinitely many values and a jump set of infinite length, even if its energy is finite. Moreover, a minimizer might in principle contain grains whose orientation does not occur in the exterior datum, used as intermediate phases between the prescribed ones.
Our first result excludes these phenomena for strictly concave tensions and shows that for merely concave tensions there is at least one minimizer with the same structure.

\begin{theorem}\label{thm:intro-main}
Let $m\ge1$ and let $G:[0,\pi/m]\to[0,\infty)$ be continuous, concave and nondecreasing, with $G(0)=0<G(t)$ for $t>0$. Assume that the exterior datum is a Caccioppoli partition with values in a finite set $B\subset X_m$.
\begin{enumerate}
 \item[\textup{(i)}] Among the microrotations with the given exterior datum there is a minimizer of \eqref{eq:intro} which is a Caccioppoli partition with values in $B$ and has no grain enclosed in $\Omega$.
 \item[\textup{(ii)}] If $G$ is strictly concave, every minimizing microrotation is a Caccioppoli partition with values in $B$. Moreover none of its grains is enclosed in $\Omega$.
\end{enumerate}
\end{theorem}

In particular, under strict concavity every minimizing microrotation has a jump set of finite length, and no new orientation is nucleated in the interior. The statement is global: no bound on the number of grains, or on the length of the jump set of the competitors, is required. The precise statements are Theorem~\ref{thm:rounding} and Corollary~\ref{cor:noislands}.

The proof is a random rounding in the target. The set $B$ divides the circle $X_m$ into arcs. In each arc we choose a random threshold and project the points of the arc onto its two endpoints, with the same threshold for all the points of the arc and independent thresholds for different arcs. By concavity, the expected tension between two projected orientations does not exceed the tension between the original ones, and a coarea argument shows that the projection of a microrotation is, almost surely, a Caccioppoli partition. The construction is reminiscent of the randomized rounding used for metric labeling \cite{CKR,KT}; the geometry of the circle gives the factor one, rather than an approximation factor.

\subsection*{The bicrystal problem}
As a first application we consider the sharp-interface version of the configuration studied in \cite{LL} for small-angle grain boundaries. We call the minimization problem with two orientations prescribed on the opposite vertical sides of a rectangle and the horizontal sides left free the \emph{bicrystal problem}; see Section~\ref{sec:bicrystal} for the precise formulation of the boundary conditions.

\begin{theorem}\label{thm:intro-bicrystal}
Let $m\ge1$ and let $\Gamma:[0,\pi/m]\to[0,\infty)$ be continuous and such that $\Gamma\circ d_m$ is a metric on $X_m$. Consider the bicrystal problem in a square of side length $H$ with distinct orientations $a=[R_\alpha]$ and $b=[R_\beta]$ prescribed on the lateral sides. The minimum energy is
\[
 H\,\Gamma(d_m(a,b)),
\]
and is attained by every bicrystal with a vertical interface. If the triangle inequality is strict for distinct triples, in particular if $\Gamma$ is nondecreasing and strictly concave, these are the only minimizers.
\end{theorem}

This result (Theorem~\ref{thm:bicrystal}) is independent of the rounding and requires only the triangle inequality; it follows from a scalar calibration. 

\subsection*{Junctions and the tension metric}
For strictly concave tensions the minimizers of Theorem~\ref{thm:intro-main} are partitions whose tensions satisfy the strict triangle inequality, and the regularity theory for immiscible fluids \cite{White,Morgan,Leonardi} applies: the interfaces form, locally in $\Omega$, a finite network of segments meeting at junctions.

We establish a criterion for the minimality of cones
against arbitrary microrotations, show that paired
calibrations extend to the entire orientation space
$X_m$, and prove uniqueness of minimizing cones
for their own exterior data.


The number of sectors of a junction depends on the
tension as a metric on $X_m$.
If the tension is Hilbertian, i.e., induced by an
isometric embedding of $X_m$ into a Hilbert space,
the images of the orientations occurring at a minimizing
junction must be coplanar (Theorem~\ref{thm:rigidity}).
In particular, for strictly Hilbertian tensions,
for which the images of any finite collection of
distinct orientations are affinely independent,
all junctions are triple.

We apply this principle to the Read--Shockley law. Writing $g_A(r)=r(A-\log r)$, there are three natural ways of continuing the small-angle law to the whole of $X_m$:
\begin{equation}\label{eq:three-laws}
 g_A\bigl(d_m\bigr),\qquad
 g_A\bigl(2\sin(d_m/2)\bigr),\qquad
 g_A\bigl(\tfrac2m\sin(m\,d_m/2)\bigr).
\end{equation}
The first is the angular law. The second is the law for the least chord distance between rotations representing the two orientations. The third is the law for the chord of $X_m$, seen as a round circle of length $2\pi/m$. The last two coincide if and only if $m=1$. For suitable $A$ all three are increasing and strictly concave in the misorientation $t=d_m$, and they all equal $t(A-\log t)+O(t^3|\log t|)$ as $t\downarrow0$.

\begin{theorem}\label{thm:intro-RS}
Let $m\ge1$ and consider the tensions \eqref{eq:three-laws}, with $A$ in their respective nondecreasing ranges \eqref{eq:ranges}.
\begin{enumerate}
 \item[\textup{(i)}] The third tension is strictly Hilbertian. Consequently all interior junctions of its minimizers, for any finite exterior datum, are triple.
 \item[\textup{(ii)}] For $m\ge2$ the second tension is not Hilbertian for $A>1+\log (2\sin (\pi/(2m)))$ and its symmetric cross of four equally spaced
 orientations is strictly stable for
 $A>A_m^*$, where $A_m^*$ is given by
 \eqref{eq:quotient-threshold}.
 \item[\textup{(iii)}] The first tension is not Hilbertian
 for $A>1+\log(\pi/m)$ and its symmetric cross is strictly
 stable for $A>\log(\pi/m)+(1+\sqrt2)\log2$.
\end{enumerate}
\end{theorem}

The stable quadruple junctions persist on an open set of boundary data (Proposition~\ref{prop:persistence}). The precise statement is Theorem~\ref{thm:RS}, and the thresholds for the crystallographic values of $m$ are collected in Table~\ref{tab:symmetry-thresholds}. For square and sixfold symmetries, and for every $A\ge1+\log2$, the second law has stable quadruple junctions while all the junctions of the third law are triple (Remark~\ref{rem:common-range}). Thus neither the small-angle law nor the crystal symmetry determines the topology of the optimal networks.


\section{Setting}\label{sec:setting}
\subsection{Orientations}\label{subsec:quotient}
Let $R_\alpha\in\SO(2)$ denote the rotation of angle $\alpha$. For an integer $m\ge1$ let $C_m=\{R_{2\pi j/m}:j=0,\ldots,m-1\}$ and
\[
 X_m=\SO(2)/C_m,\qquad \thm=\frac\pi m .
\]
We write $[R_\alpha]$ for the class of $R_\alpha$, and call the elements of $X_m$ \emph{orientations}. The \emph{misorientation} of two orientations is their quotient angular distance
\begin{equation}\label{eq:d-m}
 d_m([R_\alpha],[R_\beta])
 =\min_{j\in\Z}|\alpha-\beta+2j\thm|\in[0,\thm].
\end{equation}
Thus $(X_m,d_m)$ is a circle of length $2\thm$, with angular coordinate $\alpha\in\R/2\thm\Z$, on which $\SO(2)$ acts by translations; $\thm$ is the maximal misorientation. A \emph{lift} of an orientation is any representative of its coordinate in $\R$, and arcs of $X_m$ are always closed and oriented counterclockwise unless otherwise stated.

To speak of maps of bounded variation with values in $X_m$ we use the bijection
\begin{equation}\label{eq:q-m}
 q_m:X_m\longrightarrow\Sone\subset\R^2,\qquad
 q_m([R_\alpha])=\e^{im\alpha}.
\end{equation}
Since $|q_m(a)-q_m(b)|=2\sin(m\,d_m(a,b)/2)$, we have
\begin{equation}\label{eq:bilip}
 \tfrac2\pi\,m\,d_m(a,b)\le|q_m(a)-q_m(b)|\le m\,d_m(a,b),
\end{equation}
and $q_m$ is bi-Lipschitz. For $m=1$ it is the usual identification of $\SO(2)$ with the unit circle.

Besides $d_m$ we shall use two chord distances on $X_m$. The first is the least chord between representative rotations,
\begin{equation}\label{eq:quotient-min-chord}
 r_m(a,b)=\min_{j\in\Z}
 \bigl|\e^{i\alpha}-\e^{i(\beta+2j\thm)}\bigr|
 =2\sin\bigl(d_m(a,b)/2\bigr),
\end{equation}
where $a=[R_\alpha]$ and $b=[R_\beta]$; up to the factor $\sqrt2$ it is the least Frobenius distance between rotation matrices representing $a$ and $b$. The second is the chord of $X_m$ as a round circle of length $2\thm$,
\begin{equation}\label{eq:quotient-scaled-chord}
 s_m(a,b)=\frac1m|q_m(a)-q_m(b)|
 =\frac2m\sin\bigl(m\,d_m(a,b)/2\bigr).
\end{equation}
Both are metrics, the former being the quotient of the chord metric of $\SO(2)$ under the isometric action of $C_m$ and the latter a rescaled Euclidean distance. They coincide if and only if $m=1$; in general $s_m\le r_m\le d_m$, and $r_m$ and $s_m$ are increasing and concave functions of $t=d_m$ on $[0,\thm]$, equal to $t+O_m(t^3)$ as $t\downarrow0$.

\subsection{Isotropic tensions}
A \emph{tension} is a function of the misorientation. We use the hypothesis
\begin{equation}\tag{H}\label{hyp:G}
 \begin{gathered}
 G:[0,\thm]\longrightarrow[0,\infty)\text{ continuous, concave and nondecreasing},\\
 G(0)=0,\qquad G(t)>0\quad (t>0),
 \end{gathered}
\end{equation}
and, when needed, the superlinearity at the origin
\begin{equation}\tag{S}\label{hyp:S}
 \lim_{t\downarrow0}\frac{G(t)}t=+\infty.
\end{equation}

\begin{lemma}\label{lem:metric}
Under \eqref{hyp:G}, $\gamma(a,b):=G(d_m(a,b))$ is a metric on $X_m$, invariant under the action of $\SO(2)$, and $\gamma(a,b)\ge c_0|q_m(a)-q_m(b)|$ with $c_0=G(\thm)/\pi$. If $G$ is strictly concave, then
\begin{equation}\label{eq:strict-triangle}
 \gamma(a,c)<\gamma(a,b)+\gamma(b,c)
\end{equation}
for pairwise distinct $a,b,c$.
\end{lemma}
\begin{proof}
For $s,t>0$ with $s+t\le\thm$, concavity and $G(0)=0$ give $G(s)\ge sG(s+t)/(s+t)$ and the analogous inequality for $t$. Adding them gives subadditivity, strict if $G$ is strictly concave. If $s+t>\thm$ and $s<\thm$, then $G(\thm)\le G(s)+G(\thm-s)\le G(s)+G(t)$, with the first inequality strict in the strictly concave case; the case $s=\thm$ is immediate. Since $d_m(a,c)\le\min\{\thm,d_m(a,b)+d_m(b,c)\}$, monotonicity gives the claims on the triangle inequality. Finally $G(t)\ge G(\thm)t/\thm$ and \eqref{eq:bilip} give the lower bound.
\end{proof}

More generally, we call \emph{isotropic metric} on $X_m$ any continuous metric $\gamma$ which is invariant under the action of $\SO(2)$. By invariance and symmetry such a metric is of the form $\gamma=\Gamma(d_m)$ for a continuous $\Gamma:[0,\thm]\to[0,\infty)$.

\begin{example}\label{ex:densities}
The powers $G(t)=t^p$, $0<p<1$, are strictly concave and satisfy \eqref{hyp:G} and \eqref{hyp:S}; so do the powers of the two chords, $(2\sin(t/2))^p$ and $(\frac2m\sin(mt/2))^p$.

Let $g_A(r)=r(A-\log r)$ for $r>0$ and $g_A(0)=0$; it is strictly concave, and increasing on $[0,\e^{A-1}]$. The three \emph{Read--Shockley tensions} on $X_m$ are
\begin{equation}\label{eq:quotient-laws}
 \gamma^d_A=g_A(d_m),\qquad
 \gamma^r_A=g_A(r_m),\qquad
 \gamma^s_A=g_A(s_m),
\end{equation}
which we call the angular, the minimal-chord and the scaled-chord law, respectively. As functions of $t=d_m$ they satisfy \eqref{hyp:G} and \eqref{hyp:S}, with strict concavity, precisely for
\begin{equation}\label{eq:ranges}
 A\ge1+\log\thm,\qquad
 A\ge1+\log\sigma_m,\qquad
 A\ge1+\log(2/m),
\end{equation}
respectively, where $\sigma_m=2\sin(\thm/2)$ is the maximum of $r_m$. Since $2/m\le\sigma_m\le\thm$, all three conditions hold for $A\ge1+\log\thm$. The three laws have the same small-angle expansion
\[
 t(A-\log t)+O_{A,m}\bigl(t^3(1+|\log t|)\bigr),\qquad t=d_m\downarrow0 .
\]
\end{example}

\subsection{Microrotations}\label{subsec:micro}
Let $D\subset\R^2$ be a bounded connected Lipschitz open set.

\begin{definition}\label{def:micro}
A measurable map $u:D\to X_m$ is a \emph{microrotation} if $q_m\circ u\in\SBV(D;\R^2)$ and $\nabla(q_m\circ u)=0$ almost everywhere. $\M(D)=\M(D;X_m)$ denotes the set of microrotations in $D$.
\end{definition}

The terminology is borrowed from \cite{LL}. The jump set $J_u$, its normal $\nu_u$ and the traces $u^\pm\in X_m$ of a microrotation are those of $q_m\circ u$ (with the traces transported by $q_m^{-1}$); boundary traces $\tr u$ are defined in the same way. 
By \eqref{eq:bilip} any other bi-Lipschitz embedding of $X_m$ gives the same class. For $u\in\M(D)$, an isotropic metric $\gamma$ and a Borel set $U\subset D$ we set
\[
 \F_\gamma(u;U)=\int_{J_u\cap U}\gamma(u^-,u^+)\dd\HH^1,
\]
and we write $\F$ for $\F_\gamma$ when $\gamma=G(d_m)$ and $G$ is fixed.

We work with finite Caccioppoli partitions: we call a map with finitely many values $b_1,\ldots,b_N\in X_m$ a \emph{Caccioppoli partition} if the sets $E_i=\{u=b_i\}$ have finite perimeter in $D$. A map with finitely many values is a microrotation if and only if it is a Caccioppoli partition, and in that case
\begin{equation}\label{eq:finite-energy}
 \F_\gamma(u;D)=\sum_{i<j}\gamma_{ij}\HH^1(\partial^*E_i\cap\partial^*E_j\cap D),
 \qquad \gamma_{ij}:=\gamma(b_i,b_j);
\end{equation}
see \cite[Section~4.4, Theorem~4.17]{AFP}.
In particular, for $N\ge2$, $\sum_i\Per(E_i;D)\le 2\F_\gamma(u;D)/\min_{i\ne j}\gamma_{ij}$. We call the sets $E_i$ the \emph{phases} of $u$ and their indecomposable components in $\R^2$ (after extending their indicators by zero outside $D$) the \emph{grains}. The zero extensions have finite perimeter since $D$ is bounded and Lipschitz.

The class $\M(D)$ is strictly larger than the class of Caccioppoli partitions: a microrotation can have infinitely many values, and the condition $\nabla(q_m\circ u)=0$ does not imply $\HH^1(J_u)<\infty$, even when the energy is finite. For example, on a square one may take parallel interfaces at $x_1=2^{-k}$, $k\in\mathbb N$, with positive angular jumps whose amplitudes and tensions are summable.

We shall use repeatedly the following chain rule.
\begin{lemma}\label{lem:scalar}
Let $\gamma$ be an isotropic metric on $X_m$ and let $f:X_m\to\R$ satisfy $|f(x)-f(y)|\le\gamma(x,y)$. For every $u\in\M(D)$ with $\F_\gamma(u;D)<\infty$, the function $f\circ u$ belongs to $\SBV(D)$ and
\begin{equation}\label{eq:chainmetric}
 D(f\circ u)=(f(u^+)-f(u^-))\nu_u\,\HH^1\llcorner J_u.
\end{equation}
\end{lemma}
\begin{proof}
The function $f$ is continuous. Smoothing it by convolution in the angular coordinate with a nonnegative approximate identity we obtain smooth functions $f_k\to f$ uniformly; by invariance of $\gamma$ they satisfy $|f_k(x)-f_k(y)|\le\gamma(x,y)$.
Extending $f_k\circ q_m^{-1}$ from the circle to a smooth Lipschitz function on $\R^2$, we apply the chain rule in $\BV$ \cite[Theorem~3.96]{AFP} to $f_k\circ u$. The densities of the jump parts converge pointwise to the density in \eqref{eq:chainmetric} and are dominated by the integrable function $\gamma(u^+,u^-)$. Hence the derivatives converge in total variation, while $f_k\circ u\to f\circ u$ uniformly, and \eqref{eq:chainmetric} follows.
\end{proof}

Under the superlinearity assumption the class of microrotations is closed along sequences of bounded energy. This is the form taken in our setting by the compactness theorem in $\SBV$, and it explains the role of the Read--Shockley scaling; it is not needed for the results of the next sections.

\begin{proposition}\label{prop:compactness}
Assume \eqref{hyp:G} and \eqref{hyp:S}. Every sequence in $\M(D)$ with bounded energy has a subsequence converging in $L^1$ to a microrotation, and $\F(\cdot\,;D)$ is lower semicontinuous along such sequences.
\end{proposition}
\begin{proof}
Let $w_j=q_m\circ u_j$. By Lemma~\ref{lem:metric}, $|Dw_j|(D)\le c_0^{-1}\F(u_j;D)$, and $|w_j|=1$. Moreover, by \eqref{eq:bilip} and monotonicity, $\varphi(|w_j^+-w_j^-|)\le G(d_m(u_j^+,u_j^-))$ with $\varphi(s)=G(s/m)$ for $s\in[0,2]$, extended constantly for $s>2$, and $\varphi(s)/s\to\infty$ as $s\downarrow0$ by \eqref{hyp:S}. Ambrosio's compactness and closure theorem \cite{Amb1,Amb2}, \cite[Theorems~4.7 and~4.8]{AFP}
(applied componentwise, with zero approximate gradients) gives a subsequence converging in $L^1$ to some $w\in\SBV(D;\R^2)$ with $|w|=1$ and $\nabla w=0$ almost everywhere, that is, $w=q_m\circ u$ with $u\in\M(D)$.

For the semicontinuity, take a subsequence realizing the liminf and assume that the measures $\mu_j=\gamma(u_j^-,u_j^+)\HH^1\llcorner J_{u_j}$ converge weakly* to $\mu$. For $a\in X_m$ let $f_a=\gamma(a,\cdot)$, so that $|f_a(x)-f_a(y)|\le\gamma(x,y)$. By Lemma~\ref{lem:scalar}, $|D(f_a\circ u_j)|\le\mu_j$, and the lower semicontinuity of the total variation gives $f_a\circ u\in\BV(D)$ and $|D(f_a\circ u)|\le\mu$. We do not yet know that $\F(u;D)$ is finite, but by continuity of $f_a$ the one-sided approximate limits of this composition on $J_u$ are $f_a(u^\pm)$. Its jump variation thus gives
\[
 |\gamma(a,u^+)-\gamma(a,u^-)|\,\HH^1\llcorner J_u\le\mu .
\]
Taking the supremum of the densities over a countable dense set of $a$ we obtain $\gamma(u^-,u^+)\HH^1\llcorner J_u\le\mu$, hence $\F(u;D)\le\liminf_j\F(u_j;D)$. Notice that the semicontinuity argument does not require \eqref{hyp:S} if the limit is already known to be a microrotation.
\end{proof}

\subsection{The minimum problem}\label{subsec:problem}
Let $\Omega\Subset D$ be a Lipschitz open set and let $B=\{b_1,\ldots,b_N\}\subset X_m$ consist of $N\ge2$ distinct orientations. The \emph{exterior datum} $u_0$ is a Caccioppoli partition of $D\setminus\overline\Omega$ with values in $B$ and finite energy. The admissible class is
\begin{equation}\label{eq:admissible}
 \A=\{u\in\M(D): u=u_0\text{ a.e. on }D\setminus\overline\Omega\},
\end{equation}
and we minimize $\F(u;D)$ in $\A$. The energy in $D\setminus\overline\Omega$ is the same for all competitors, whereas the jumps across $\partial\Omega$ are counted. The class $\A$ contains competitors of finite energy, for instance the extensions of $u_0$ by a constant. The case of a constant datum, $N=1$, is trivial: the constant extension is the unique microrotation with zero energy on the connected set $D$.

\subsection{Heuristic motivation: the cell formula of Lauteri and Luckhaus}\label{subsec:LL}
In the semidiscrete model of \cite{LL} a configuration of dislocations is described by a strain field $\xi:\Omega\to\R^{2\times2}$ which is curl-free (and therefore locally a gradient) outside a defect set $S\supset\operatorname{supp}\operatorname{Curl}\xi$, with energy
\begin{equation}\label{eq:micro-energy}
\int_{\Omega\setminus B_{\lambda\varepsilon}(S)}
 \dist^2(\xi,\SO(2))\dd x+\frac1{\lambda^2}|B_{\lambda\varepsilon}(S)|,
\end{equation}
where $\varepsilon$ is the lattice spacing, $\lambda,\tau>0$ and $B_{\lambda\varepsilon}(S)$ is the $\lambda\varepsilon$-neighbourhood of $S$. The dislocations are encoded in the circulation of $\xi$: on the admissible closed curves $\ell$,
\begin{equation}\label{eq:modulus-rule}
 b_\ell:=\int_\ell\xi\dd x=0
 \quad\text{or}\quad |b_\ell|\ge\tau\varepsilon .
\end{equation}
The constraint involves only the modulus of the Burgers vector $b_\ell$: there is no preferred direction. Consequently, for $P,Q\in\SO(2)$ the transformation
\[
 \widetilde\xi(y)=P\,\xi(Q^{\mathsf T}y)\,Q^{\mathsf T},
 \qquad \widetilde S=QS,
\]
preserves the energy when the domain and the boundary prescriptions are transformed accordingly, and maps the circulation $b_\ell$ on $\ell$ to $Pb_\ell$ on $Q\ell$. Consider now the cell problem for a grain boundary: the least energy per unit length, after normalization by $\varepsilon$, of the fields which agree with a rotation $R$ on one side and with a rotation $T$ on the other side of a line with normal $\nu$. If $\Phi(R,T,\nu)$ denotes its value, the invariance above gives
\[
 \Phi(PRQ^{\mathsf T},PTQ^{\mathsf T},Q\nu)=\Phi(R,T,\nu).
\]
Since planar rotations commute, the choice $P=Q$ shows that $\Phi$ does not depend on $\nu$; the choice $Q=I$ shows that it is invariant under left rotations, and it is symmetric in $R$ and $T$. Hence
\[
 \Phi(R,T,\nu)=G\bigl(d_1(R,T)\bigr),
\]
an isotropic density depending only on the misorientation, of the form \eqref{eq:intro}. The cell problem is consistent with the Read--Shockley scaling $\theta|\log\theta|$ at small misorientation; see \cite{LL} and, for a rigorous sharp-interface limit under a fixed-lattice constraint on the circulation, \cite{FGS}.
We stress that passing to the quotient $X_m$ and assuming concavity of $G$ are additional modelling choices.


\section{Reduction to finite Caccioppoli partitions}\label{sec:finite}
\subsection{A random projection}
Order the points $b_1,\ldots,b_N$ of $B$ counterclockwise, with cyclic indices. Choose lifts $\beta_1<\cdots<\beta_N<\beta_1+2\thm$, set $\beta_{N+1}=\beta_1+2\thm$, and let $I_k$ be the arc from $b_k$ to $b_{k+1}$, of length $L_k=\beta_{k+1}-\beta_k$. The coordinate of a point $x\in I_k$ with lift $\varphi\in[\beta_k,\beta_{k+1}]$ is $s_k(x)=(\varphi-\beta_k)/L_k\in[0,1]$. On the probability space $(0,1)^N$ with the product Lebesgue measure we choose independent thresholds $t=(t_1,\ldots,t_N)$. The projection $P_t:X_m\to B$ fixes $B$ and is defined in the interior of each arc by
\begin{equation}\label{eq:projection}
 P_t(x)=\begin{cases} b_k & \text{if } s_k(x)\le t_k,\\ b_{k+1}&\text{if } s_k(x)>t_k,\end{cases}\qquad x\in I_k\setminus\{b_k,b_{k+1}\}.
\end{equation}

\begin{lemma}[Rounding inequality]\label{lem:round}
Under \eqref{hyp:G}, for all $x,y\in X_m$,
\begin{equation}\label{eq:round}
 \E\,\gamma(P_tx,P_ty)\le\gamma(x,y).
\end{equation}
If $G$ is strictly concave, the inequality is strict whenever $x\ne y$ and $\{x,y\}\not\subset B$.
\end{lemma}
\begin{proof}
The claim is trivial if $x=y$ or if both points belong to $B$.

\emph{Points in one arc.} Let $I_k$ contain both points, with coordinates $s\le s'$, and put $\rho=s'-s$. The two points are projected to distinct endpoints with probability $\rho$. The misorientation of the endpoints is $\delta_k=\min\{L_k,2\thm-L_k\}>0$. Thus
\[
 \E\gamma(P_tx,P_ty)=\rho\,G(\delta_k)\le G(\rho\,\delta_k)
 \le G\bigl(\min\{\rho L_k,2\thm-\rho L_k\}\bigr)=\gamma(x,y),
\]
where we used $\rho\,\delta_k\le\rho L_k$ and $\rho\,\delta_k\le\rho(2\thm-L_k)\le2\thm-\rho L_k$. In the strictly concave case the first inequality is strict if $0<\rho<1$, and $\rho=1$ only if $x,y\in B$.

\emph{Points in different arcs.}
Let $x\in I_k$ and $y\in I_l$, with $k\ne l$.
Exchanging the two points if necessary, we may assume
that $k<l$. Hence
\[
\beta_k<\beta_{k+1}\le\beta_l
<\beta_{l+1}\le\beta_k+2\thm.
\]
Let $\varphi$ and $\psi$ be the lifts of $x$ and $y$
in their respective intervals, and let $\Phi$ and
$\Psi$ be the corresponding random lifted coordinates
of $P_tx$ and $P_ty$. By construction,
\[
\E\Phi=\varphi,\qquad \E\Psi=\psi,
\qquad 0\le\Psi-\Phi\le2\thm.
\]
Define
\[
h(s)=G(\tau(s)),\qquad
\tau(s)=\min\{s,2\thm-s\},
\qquad s\in[0,2\thm].
\]
Since $\tau$ is concave and $G$ is concave and
nondecreasing, the function $h$ is concave.
Jensen's inequality therefore yields
\[
\E\,\gamma(P_tx,P_ty)
=\E\,h(\Psi-\Phi)\le h(\E\Psi-\E\Phi)=h(\psi-\varphi)=\gamma(x,y).
\]
Assume now that $G$ is strictly concave.
We first observe that $h$ is strictly concave.
Indeed, let $s_0\ne s_1$ and $\lambda\in(0,1)$.
If $\tau(s_0)\ne\tau(s_1)$, then
\[
h((1-\lambda)s_0+\lambda s_1)
\ge G((1-\lambda)\tau(s_0)+\lambda\tau(s_1))
>(1-\lambda)h(s_0)+\lambda h(s_1).
\]
If instead $\tau(s_0)=\tau(s_1)$, the points
$s_0$ and $s_1$ lie on opposite sides of $\thm$.
Consequently,
\[
\tau((1-\lambda)s_0+\lambda s_1)
>\tau(s_0),
\]
and the strict inequality follows from the strict
monotonicity of $G$.
Then, since the thresholds associated with
distinct arcs are independent,
\[
\operatorname{Var}(\Psi-\Phi)
=\operatorname{Var}(\Psi)+\operatorname{Var}(\Phi).
\]
If at least one of the two points does not belong
to $B$, at least one of these variances is positive.
Thus $\Psi-\Phi$ is not constant, and the strict
concavity of $h$ makes Jensen's inequality strict.
\end{proof}

\begin{figure}[ht]
	\centering
	\begin{tikzpicture}[scale=1.03,>=Stealth]
		\draw[gray!65] (0,0) circle (1.65);
		\foreach \a/\lab in {15/b_1,105/b_2,215/b_3,285/b_4}{\fill (\a:1.65) circle (2pt) node[shift={(\a:.29)}] {$\lab$};}
		\draw[very thick,blue!65!black,->] (36:1.65) arc (36:18:1.65);
		\draw[very thick,blue!65!black,->] (78:1.65) arc (78:102:1.65);
		\fill[blue!65!black] (36:1.65) circle (1.9pt) node[shift={(36:-.30)}] {$x$};
		\fill[blue!65!black] (78:1.65) circle (1.9pt) node[shift={(78:-.30)}] {$y$};
		\draw[red!70!black,thick] (57:1.48)--(57:1.82) node[above right] {$t_1$};
		\node at (0,0) {$X_m$};
		\begin{scope}[xshift=4.4cm,yshift=.1cm]
			\draw[thick] (0,0)--(3.2,0);
			\foreach \x/\lab in {0/b_1,.75/x,2.1/y,3.2/b_2}{\fill (\x,0) circle (1.6pt) node[below=3pt] {$\lab$};}
			\draw[red!70!black,thick] (1.4,-.14)--(1.4,.15) node[above] {$t_1$};
			\draw[blue!65!black,->] (.72,.19)--(.08,.19);
			\draw[blue!65!black,->] (2.13,.19)--(3.12,.19);
			\node[align=center] at (1.6,-1.15) {One common threshold\\on each arc};
		\end{scope}
	\end{tikzpicture}
	\caption{The random projection. Two points in the same arc are separated by the rounding exactly when the random threshold lies between them. The thresholds of distinct arcs are independent.}\label{fig:round}
\end{figure}
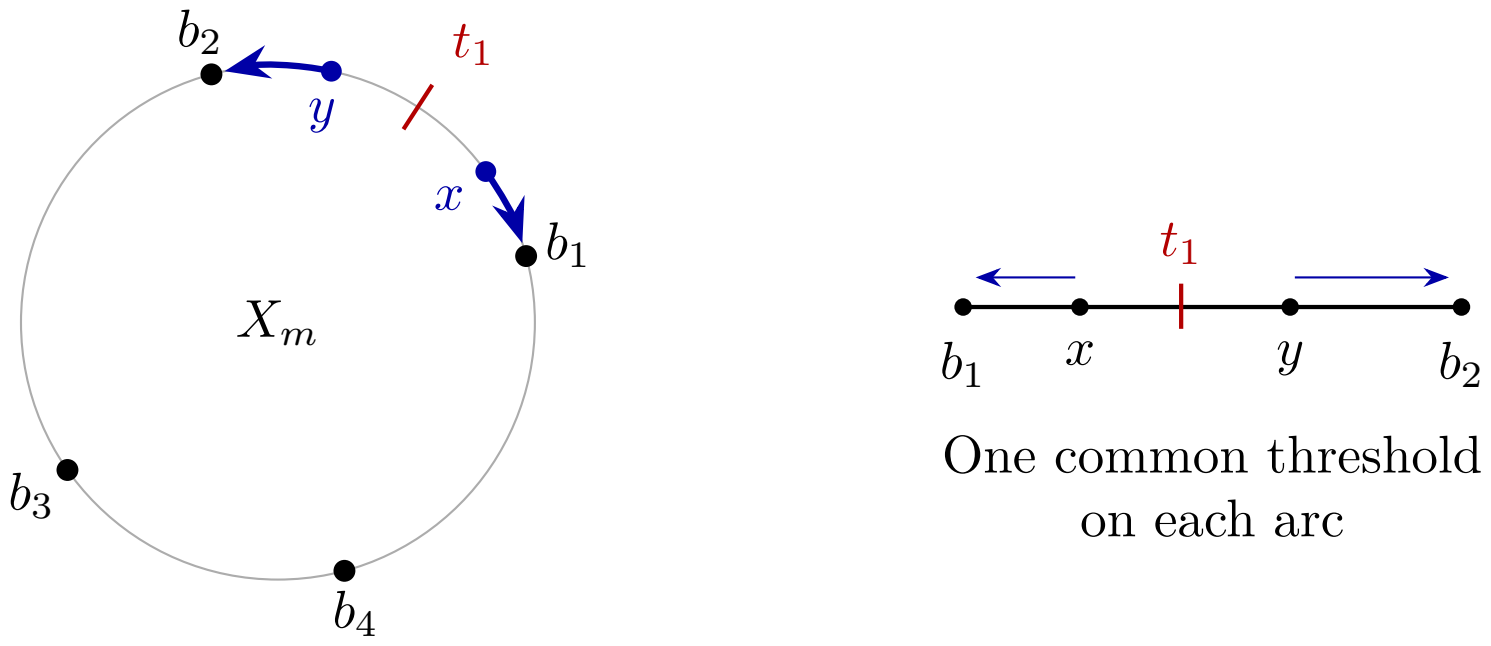

The projection \eqref{eq:projection} is not continuous. The following lemma justifies its composition with a general microrotation, which need not be a Caccioppoli partition.
\begin{lemma}\label{lem:coarea}
Let $u\in\M(D)$. For almost every $t\in(0,1)^N$ the map $P_t\circ u$ is a Caccioppoli partition with values in $B$ and, up to $\HH^1$-null sets,
\begin{equation}\label{eq:jump-projection}
 J_{P_t\circ u}\subset J_u,\qquad
 (P_t\circ u)^\pm=P_t(u^\pm)\quad\text{on }J_u ,
\end{equation}
where on $J_u$ the projected values are understood as the one-sided approximate limits with respect to $\nu_u$, and may coincide. Consequently, 
\begin{equation}\label{eq:energy-proj}
 \F(P_t\circ u;D)=\int_{J_u}\gamma\bigl(P_t(u^-),P_t(u^+)\bigr)\dd\HH^1.
\end{equation}
\end{lemma}
\begin{proof}
Set $w=q_m\circ u$. By the coarea formula applied to the first component of $w$, there exists $s\in(-1,1)$ such that $E=\{w_1>s\}$ has finite perimeter,
\[
|D\1_E|(D\setminus J_u)=0, \qquad |\{w_1=s\}|=0.
\]
The two points of $\Sone$ with first coordinate $s$	divide the circle into two arcs. Choose a determination of the angular coordinate with its cut at one of these points. 
Its restrictions to the two arcs extend separately to Lipschitz functions $f_1,f_2$ on $\Sone$. By the chain and product rules in $\SBV$, the lifting
\[
v=\1_E f_1(w)+\1_{D\setminus E}f_2(w)
\]
belongs to $\SBV(D)$ and satisfies $|Dv|(D\setminus J_u)=0$. Applying the coarea formula to $v$, we deduce that for almost every $\lambda\in(0,2\pi)$,
\[
\Per(\{v>\lambda\};D)<\infty,
\qquad
|D\1_{\{v>\lambda\}}|(D\setminus J_u)=0.
\]
We may also assume that $|\{v=\lambda\}|=0$.
The angular coordinate of each random cut point
has an absolutely continuous distribution.
Thus, almost surely, all the cut points correspond to levels satisfying the preceding properties.
Since each phase of $P_t\circ u$ is the preimage under $v$ of an interval, or of the union of two intervals if the arc contains the cut of the lifting, it follows that $P_t\circ u$ is a Caccioppoli partition and that
\[
J_{P_t\circ u}\subset J_u
\quad\text{up to $\HH^1$-null sets}.
\]
Finally, since $\HH^1\llcorner J_u$ is $\sigma$-finite, Fubini's theorem shows that, for almost every $t$,
	neither $u^+$ nor $u^-$ is a cut point at
	$\HH^1$-almost every point of $J_u$.
	The projection $P_t$ is locally constant away from
	the cut points, so that
	\[
	(P_t\circ u)^\pm=P_t(u^\pm).
	\]
	This proves \eqref{eq:jump-projection}, and
	\eqref{eq:energy-proj} follows immediately.
\end{proof}

\subsection{The reduction theorem}
\begin{theorem}\label{thm:rounding}
Assume \eqref{hyp:G}, and let $\A$ be the admissible class \eqref{eq:admissible} for an exterior datum with values in the finite set $B$.
\begin{enumerate}
 \item[\textup{(i)}] For every $u\in\A$ with finite energy there exists a Caccioppoli partition $v\in\A$ with values in $B$ such that $\F(v;D)\le\F(u;D)$.
In particular the minimum problem in $\A$ has a solution which is a Caccioppoli partition with values in $B$.
 \item[\textup{(ii)}] If $G$ is strictly concave, every minimizer in $\A$ is a Caccioppoli partition with values in $B$. 
\end{enumerate}
\end{theorem}
\begin{proof}
(i) By Lemma~\ref{lem:coarea}, $P_t\circ u$ is a Caccioppoli partition for almost every $t$, and it belongs to $\A$ because $P_t$ fixes $B$. By Tonelli's theorem, \eqref{eq:energy-proj} and Lemma~\ref{lem:round},
\begin{equation}\label{eq:expect-energy}
 \E\,\F(P_t\circ u;D)=\int_{J_u}\E\,\gamma\bigl(P_t(u^-),P_t(u^+)\bigr)\dd\HH^1
 \le\int_{J_u}\gamma(u^-,u^+)\dd\HH^1=\F(u;D).
\end{equation}
Hence some realization $v=P_t\circ u$ has no greater energy. Since the minimum exists among the Caccioppoli partitions with values in $B$, (i) follows.

(ii) Let $u$ be a minimizer and suppose that $u$ is not $B$-valued almost everywhere. We cannot assume that some level set $\{u=a\}$, $a\notin B$, has positive measure. Instead, let $h=\dist(q_m(\cdot),q_m(B))$, a Lipschitz function on $X_m$. Then $h\circ u>0$ on a set of positive measure, while $h\circ u=0$ in $D\setminus\overline\Omega$. Since $D$ is connected, $D(h\circ u)\ne0$; by the chain rule it is the jump measure $(h(u^+)-h(u^-))\nu_u\HH^1\llcorner J_u$. It follows that the set
\[
 \{z\in J_u:\ \{u^+(z),u^-(z)\}\not\subset B\}
\]
has positive $\HH^1$ measure. On this set the inequality of Lemma~\ref{lem:round} is strict, so that the inequality in \eqref{eq:expect-energy} is strict, and some realization of $P_t\circ u$ has strictly smaller energy than $u$. This contradicts the minimality. Hence $u$ is $B$-valued, and it is a Caccioppoli partition by Section~\ref{subsec:micro}.
\end{proof}

\begin{corollary}[No enclosed grains]\label{cor:noislands}
Assume \eqref{hyp:G}. There is a $B$-valued minimizer in $\A$ every grain of which has positive area in $D\setminus\overline\Omega$. If $G$ is strictly concave, every minimizer in $\A$ has this property.
\end{corollary}
\begin{proof}
Let $u$ be a $B$-valued minimizer, and suppose that a grain $E$ of its phase $F=\{u=a\}$ satisfies $|E\setminus\overline\Omega|=0$. Perimeter additivity in the decomposition into indecomposable components (see \cite[Exercises~4.8--4.10]{AFP} and \cite[Theorem~1]{ACMM}) yields
\[
 \Per(F;D)=\Per(E;D)+\Per(F\setminus E;D).
\]
Thus $\partial^*E\cap D$ has no interface with the remainder of the same phase, up to $\HH^1$-null sets. For $b\in B\setminus\{a\}$ let
\[
 \ell_b=\HH^1\bigl(\partial^*E\cap\partial^*\{u=b\}\cap D\bigr);
\]
at least one of these numbers is positive, since $D$ is connected and $\Omega\Subset D$. Changing the orientation of $E$ to $z\in B$ changes the energy by $\Lambda(z)-\Lambda(a)$, where
\[
 \Lambda(z)=\sum_{b\in B\setminus\{a\}}\ell_bG(d_m(z,b)).
\]
If only one $\ell_b$ is positive, merging $E$ with that phase strictly decreases the energy.
Otherwise, let
\[
B_E=\{b\in B\setminus\{a\}:\ell_b>0\}
\]
and consider the random projection $P_t^E$ onto $B_E$.
The orientation $a$ lies in an open arc whose endpoints
$b',b''$ are consecutive in $B_E$.
Thus $P_t^E(a)$ takes the values $b'$ and $b''$
with probabilities $1-\lambda$ and $\lambda$,
respectively, for some $\lambda\in(0,1)$.
Since $P_t^E(b)=b$ for every $b\in B_E$,
Lemma~\ref{lem:round} yields
\[
\E\,\gamma(P_t^E(a),b)\le\gamma(a,b).
\]
Multiplying by $\ell_b$ and summing over $b\in B_E$,
we obtain
\[
\min\{\Lambda(b'),\Lambda(b'')\}
\le \E\,\Lambda(P_t^E(a))
\le \Lambda(a).
\]
If $G$ is strictly concave, the last inequality
is strict by Lemma~\ref{lem:round}, since $a\notin B_E$.

For merely concave $G$ choose a $B$-valued minimizer of smallest $\HH^1(J_u)$; such a choice exists by the compactness and semicontinuity of finite partitions, since their total perimeter is $2\HH^1(J_u)$. The relabelling above does not increase the energy and strictly reduces the length of the jump set: it eliminates the positive-length interface of $E$ with the chosen neighbour and creates no new interfaces, by perimeter additivity. This contradicts the choice of $u$.
\end{proof}


\subsection{The bicrystal problem}\label{sec:bicrystal}
We formulate the bicrystal problem for a general rectangle. Two orientations are prescribed in exterior strips adjoining the vertical sides, while the horizontal sides are free. The energy includes jumps across the vertical sides.
Let $a,b\in X_m$ be distinct and let $W,H,\eta>0$. Set
\[
 Q=(-W,W)\times(0,H),\qquad D=(-W-\eta,W+\eta)\times(0,H).
\]
The square of side length $H$ corresponds to $W=H/2$. Let $\A_{\rm lat}$ be the class of the microrotations $u\in\M(D)$ such that $u=a$ on $(-W-\eta,-W)\times(0,H)$ and $u=b$ on $(W,W+\eta)\times(0,H)$. For $s\in[-W,W]$ the \emph{vertical bicrystal} with interface $\{x_1=s\}$ is
\begin{equation}\label{eq:bicrystal}
 u_s(x)=\begin{cases}a&\text{if }x_1<s,\\b&\text{if }x_1>s.\end{cases}
\end{equation}
The case of a symmetric tilt boundary corresponds to $a=[R_{-\theta}]$ and $b=[R_\theta]$ with $0<\theta\le\thm/2$, for which $d_m(a,b)=2\theta$.

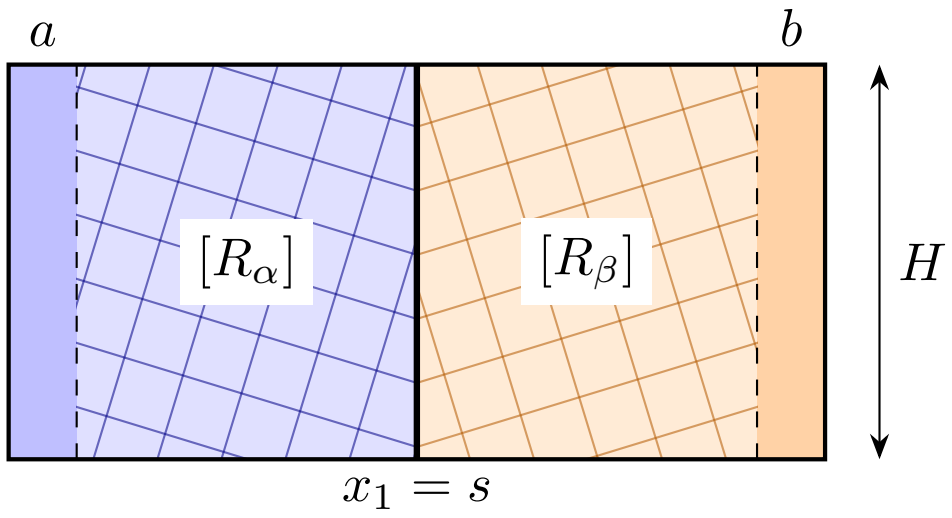
\begin{figure}[ht]
\centering
\begin{tikzpicture}[scale=.90,>=Stealth]
\fill[blue!12] (-3,-1.45) rectangle (0,1.45);
\fill[orange!16] (0,-1.45) rectangle (3,1.45);
\fill[blue!25] (-3,-1.45) rectangle (-2.5,1.45);
\fill[orange!35] (2.5,-1.45) rectangle (3,1.45);
\begin{scope}
\clip (-2.5,-1.45) rectangle (0,1.45);
\begin{scope}[rotate=-17]
\foreach \x in {-5,-4.55,...,4.9}{\draw[blue!52!black,opacity=.55] (\x,-3)--(\x,3);}
\foreach \y in {-4,-3.55,...,4.1}{\draw[blue!52!black,opacity=.55] (-5,\y)--(5,\y);}
\end{scope}
\end{scope}
\begin{scope}
\clip (0,-1.45) rectangle (2.5,1.45);
\begin{scope}[rotate=17]
\foreach \x in {-5,-4.55,...,4.9}{\draw[orange!70!black,opacity=.55] (\x,-3)--(\x,3);}
\foreach \y in {-4,-3.55,...,4.1}{\draw[orange!70!black,opacity=.55] (-5,\y)--(5,\y);}
\end{scope}
\end{scope}
\draw[thick] (-3,-1.45) rectangle (3,1.45);
\draw[dashed] (-2.5,-1.45)--(-2.5,1.45) (2.5,-1.45)--(2.5,1.45);
\draw[very thick] (0,-1.45)--(0,1.45);
\node[fill=white,inner sep=3pt] at (-1.25,0) {$[R_\alpha]$};
\node[fill=white,inner sep=3pt] at (1.25,0) {$[R_\beta]$};
\draw[<->] (3.4,-1.45)--(3.4,1.45) node[midway,right] {$H$};
\node[below] at (0,-1.45) {$x_1=s$};
\node[above] at (-2.75,1.45) {$a$};
\node[above] at (2.75,1.45) {$b$};
\end{tikzpicture}
\caption{The bicrystal with lateral conditions. The shaded outer strips impose the two orientations; the horizontal sides are free. The lattice lines are schematic: the variable is the orientation field.}\label{fig:bicrystal}
\end{figure}

The following result does not use the rounding, nor the concavity of the tension: it holds for every isotropic metric.

\begin{theorem}[Bicrystal problem]\label{thm:bicrystal}
Let $\gamma$ be an isotropic metric on $X_m$. Then
\begin{equation}\label{eq:bicrystalmin}
 \min_{u\in\A_{\rm lat}}\F_\gamma(u;D)=H\,\gamma(a,b),
\end{equation}
and every vertical bicrystal $u_s$, $s\in[-W,W]$, is a minimizer. If $\gamma$ satisfies the strict triangle inequality \eqref{eq:strict-triangle} for pairwise distinct orientations, the vertical bicrystals are the only minimizers.
\end{theorem}
\begin{proof}
Put $c=\gamma(a,b)$ and
\begin{equation}\label{eq:calibscalar}
 f(x)=\frac{\gamma(a,x)-\gamma(b,x)+c}{2}.
\end{equation}
Then $f(a)=0$, $f(b)=c$ and $|f(x)-f(y)|\le\gamma(x,y)$ by the triangle inequality. Let $u\in\A_{\rm lat}$ have finite energy. By Lemma~\ref{lem:scalar} the function $w=f\circ u$ has only jump derivative, and on almost every horizontal line it has the values $0$ and $c$ on the left and on the right strip, respectively. Hence
\begin{equation}\label{eq:calibflux}
 Hc=D_1w(D)
 =\int_{J_u}(f(u^+)-f(u^-))\,\nu_{u,1}\dd\HH^1
 \le\int_{J_u}\gamma(u^+,u^-)\,|\nu_{u,1}|\dd\HH^1\le\F_\gamma(u;D).
\end{equation}
Each $u_s$ has a vertical jump segment of length $H$ and attains equality.

Assume now that the triangle inequality is strict for distinct triples, and let $u$ be a minimizer. For $x\ne y$, the equality $|f(x)-f(y)|=\gamma(x,y)$ requires $|\gamma(a,x)-\gamma(a,y)|=\gamma(x,y)=|\gamma(b,x)-\gamma(b,y)|$, hence $a,b\in\{x,y\}$. Thus equality in \eqref{eq:calibflux} forces $\{u^+,u^-\}=\{a,b\}$ and $|\nu_{u,1}|=1$ at $\HH^1$-almost every jump point. By Lemma~\ref{lem:scalar} the function $\min\{\gamma(a,u),\gamma(b,u)\}$ has then zero derivative; since it vanishes on the two strips, $u\in\{a,b\}$ almost everywhere. Moreover $D_2w=0$ and $D_1w\ge0$, so that $w$ is a nondecreasing function of $x_1$ with values in $\{0,c\}$, equal to $0$ on the left strip and to $c$ on the right strip. Therefore $w=f\circ u_s$ and $u=u_s$ for some $s\in[-W,W]$.
\end{proof}

By Lemma~\ref{lem:metric}, Theorem~\ref{thm:bicrystal} applies to every tension satisfying \eqref{hyp:G}, with the stated classification of all minimizers if $G$ is strictly concave. In particular, for the symmetric tilt boundary between $[R_{-\theta}]$ and $[R_\theta]$, $0<\theta\le\thm/2$, the minimal energy is
\[
 H\,G(2\theta),
\]
and for each of the Read--Shockley tensions \eqref{eq:quotient-laws}, in the ranges \eqref{eq:ranges}, the minimizers are exactly the vertical bicrystals of the two orientations: no intermediate orientation, and no other geometry of the interface, can lower the energy.
%
Note that uniqueness fails in general even with two orientations.

\begin{proposition}\label{prop:nonunique}
Let $\Omega=(0,1)^2$ and $D=(-\eta,1+\eta)^2$, and let the exterior datum be equal to $a$ where $x_2<0$ or $x_2>1$, and to $b\ne a$ in the rest of $D\setminus\overline\Omega$. If $G$ is strictly concave, the minimizers are exactly the two maps which are constant in $\Omega$, equal to $a$ or to $b$. Their energy in $\overline\Omega$, including boundary jumps, is $2\gamma(a,b)$.
\end{proposition}
\begin{proof}
By Theorem~\ref{thm:rounding} every minimizer $u$ takes the values $a$ and $b$ only. Let $E=\{u=a\}\cap\Omega$. Every horizontal line which meets $E$ in a set of positive length carries at least two jumps of $u$ in $\overline\Omega$, since $u=b$ on both sides of $\Omega$; every vertical line which meets $\Omega\setminus E$ in a set of positive length carries at least two jumps, since $u=a$ above and below $\Omega$. By Fubini's theorem, either almost every horizontal line meets $E$ in positive length, or almost every vertical line meets $\Omega\setminus E$ in positive length: otherwise there would be a set of positive measure of horizontal lines on which $u=b$ almost everywhere and a set of positive measure of vertical lines on which $u=a$ almost everywhere, and the product of the two sets would have positive area. In the first case the slicing formula gives $\int_{J_u\cap\overline\Omega}|\nu_{u,1}|\dd\HH^1\ge2$, in the second case the same inequality for $\nu_{u,2}$. Hence $\HH^1(J_u\cap\overline\Omega)\ge2$, with equality for the two constant maps. In the first case equality forces $\nu_{u,2}=0$ almost everywhere on $J_u\cap\overline\Omega$; by vertical slicing, and since $u=a$ above and below the square, $u=a$ in $\Omega$. In the second case, similarly, $u=b$ in $\Omega$.
\end{proof}

\section{Junctions of minimizing networks}\label{sec:cones}
Throughout this section $G$ satisfies \eqref{hyp:G} and is strictly concave, and $\gamma=G(d_m)$. By Theorem~\ref{thm:rounding} every minimizer in $\A$ is a Caccioppoli partition with values in $B$, and by Lemma~\ref{lem:metric} the tensions $\gamma_{ij}$ satisfy the strict triangle inequality. We denote by $\Dk_r(p)$ the open disk of radius $r$ centred at $p$, and $\Dk_r=\Dk_r(0)$.

\subsection{Local structure}
The regularity of minimizing partitions with strict triangle inequalities is classical; see in particular \cite[Theorem~4.3 and Remark~4.5]{Morgan}, \cite[Theorem~3.1]{Leonardi} and \cite[Theorem~2.1]{Futer}, the last for planar networks without volume constraints. In our setting we can give a short direct argument, since the random projection provides the required phase-elimination estimate.

\begin{lemma}[Phase elimination by rounding]\label{rem:infiltration}
There is $\varepsilon_0>0$, depending only on $B$ and $G$, such that the following holds. If $u$ is a $B$-valued local minimizer in $\Dk_r(p)$ and $\emptyset\ne B_0\subset B$, then
\[
 |\{u\notin B_0\}\cap\Dk_r(p)|\le\varepsilon_0r^2
 \quad\Longrightarrow\quad u\in B_0\quad\text{a.e. in }\Dk_{r/2}(p).
\]
\end{lemma}
\begin{proof}
The assertion is trivial if $B_0=B$. Otherwise let $P_t$ be the random projection onto $B_0$ (a constant if $B_0$ is a singleton). By Lemma~\ref{lem:round} there is $\delta>0$ such that
\[
 \E\gamma(P_ta,P_tb)\le\gamma(a,b)-\delta
\]
for all distinct $a,b\in B$ not both in $B_0$. Write $E=\{u\notin B_0\}$, $\alpha(s)=|E\cap\Dk_s(p)|$ and $\gamma_{\max}=\max_{a,b\in B}\gamma(a,b)$. Comparing with the projection inside $\Dk_s(p)$, left unchanged outside, and averaging at radii for which the slice and the two traces coincide a.e. on the circle, we obtain
\[
 \delta\,\Per(E;\Dk_s(p))\le\gamma_{\max}\alpha'(s)
 \qquad\text{for a.e. }s\in(0,r).
\]
Indeed the energy gain is at least $\delta\Per(E;\Dk_s(p))$ and the gluing cost is at most $\gamma_{\max}\HH^1(E\cap\partial\Dk_s(p))$. By the planar isoperimetric inequality,
\[
 2\sqrt\pi\,\sqrt{\alpha(s)}
 \le \Per(E;\Dk_s(p))+\alpha'(s)
 \le(1+\gamma_{\max}/\delta)\alpha'(s).
\]
If $\alpha(r/2)>0$, integrating the resulting lower bound for $(\sqrt\alpha)'$ on $(r/2,r)$ gives $\alpha(r)\ge c r^2$ for some $c>0$. Taking $\varepsilon_0<c$, uniformly over the finitely many possible $B_0$, proves the claim.
\end{proof}

\begin{theorem}\label{thm:regularity}
Let $u$ be a minimizer in $\A$. Locally in $\Omega$, the support of the interfacial measure $\gamma(u^-,u^+)\HH^1\llcorner J_u$ is a finite network of segments. Away from a relatively closed, locally finite set of junctions, the network is locally a straight line. Near a junction $p$ the network coincides with a cone with vertex $p$ consisting of at least three rays, and the associated partition is minimizing, for its own exterior datum, in every sufficiently small disk centred at $p$.
\end{theorem}
\begin{proof}
Write $\mu=\gamma(u^-,u^+)\HH^1\llcorner J_u$, $e(r)=\mu(\Dk_r(p))$ and $\rho(x)=|x-p|$. At almost every radius $r$ the trace is a finite partition of the circle, with total jump cost
\[
 S(r)=\sum_{x\in J_u\cap\partial\Dk_r(p)}\gamma(u^-(x),u^+(x)).
\]
The radial extension of this trace has energy $rS(r)$, so minimality gives $e(r)\le rS(r)$. Coarea on $J_u$ gives $S(r)\dd r\le\mathrm de(r)$ as measures in the radius, since $|\nabla^{J_u}\rho|\le1$. The two inequalities imply $\mathrm d(e(r)/r)\ge0$, so $e(r)/r$ is nondecreasing. Comparison with a constant on the disk also gives $e(r)\le2\pi\gamma_{\max}r$, where $\gamma_{\max}=\max_{a,b\in B}\gamma(a,b)$. In particular the density $\Theta=\lim_{r\downarrow0}e(r)/r$ exists and is finite.

For any sequence $r_j\downarrow0$, the rescalings $u_j(x)=u(p+r_jx)$ have uniformly bounded energy on compact subsets. By \eqref{eq:finite-energy} and BV compactness they converge along a subsequence in $L^1_{\rm loc}$ to a $B$-valued partition $v$. The limit is locally minimizing and the energies converge on almost every disk: 
indeed, by polar integration and after passing
to a further subsequence, for almost every radius $s$
the traces on $\partial\Dk_s$ converge in $L^1$ and the interfacial measures of the circle are zero. Since $B$ is finite, gluing a competitor equal to $v$ near that circle into $u_j$ costs at most
\[
 \gamma_{\max}\HH^1(\{\tr u_j\ne\tr v\}\cap\partial\Dk_s)\longrightarrow0.
\]
Minimality and lower semicontinuity then give the asserted local minimality and, by taking $v$ itself as competitor, convergence of the energies. By scaling and continuity from below it follows that $\F(v;\Dk_s)=\Theta s$ for every $s>0$. For $v$ write $\rho_0(x)=|x|$; the radial comparison implies $S_v(s)\ge\Theta$ a.e.; on any annulus the coarea formula therefore gives
\[
 \Theta(b-a)\le\int_a^b S_v(s)\dd s
 =\int_{J_v\cap(\Dk_b\setminus\overline\Dk_a)}
  \gamma(v^-,v^+)|\nabla^{J_v}\rho_0|\dd\HH^1
 \le\Theta(b-a).
\]
Thus $\nu_v\cdot x=0$ at almost every jump away from the origin. Slicing in polar coordinates (applied to the pure-jump map $q_m\circ v$) shows that the limit is constant along almost every ray. Its traces on almost every circle have finitely many jumps, so $v$ is a cone with finitely many sectors, possibly constant or a two-phase half-plane partition.

Call $p$ a junction if at least three distinct labels occur with positive area in every neighbourhood of $p$. This set is relatively closed. Outside it ordinary planar perimeter minimality gives locally a straight interface or a constant partition. If distinct junctions $p_j$ accumulated at $p\in\Omega$, take $r_j=|p_j-p|$ in the preceding blow-up argument, with $(p_j-p)/r_j\to y\in\partial\Dk_1$. The limit cone uses at most two labels $B_0$ in a small disk centred at $y$. By convergence and Lemma~\ref{rem:infiltration}, the rescalings $u_j$ use only those labels in the concentric disk of half the radius for large $j$, contradicting the presence of the junctions $(p_j-p)/r_j$.

Finally take $\Dk_R(p)$ containing no junction other than possibly $p$. Every straight portion of the interface meeting $\Dk_{R/2}(p)$ extends to the outer circle at least at one end (the other end may be $p$), so has length at least $R/2$. Finiteness of the energy gives finitely many such portions. Shrinking the disk leaves only those emanating from $p$; at least three meet there if $p$ is a junction. The partition is constant in each complementary sector and minimizes for its own exterior datum by gluing in the conical neighbourhood.
\end{proof}

\subsection{Cones, calibrations and reciprocal polygons}
A \emph{cone} $C$ is a partition of $\R^2$ into $n\ge2$ sectors with common vertex the origin. We denote by $e_1,\ldots,e_n\in\Sone$ the directions of its rays, ordered counterclockwise, with cyclic indices; the sector $S_j$ between $e_j$ and $e_{j+1}$ has opening $\alpha_j\in(0,2\pi)$ and carries the orientation $a_j\in X_m$, with $a_{j-1}\ne a_j$. The tension of the ray $e_j$ is $\gamma_j=\gamma(a_{j-1},a_j)$. We say that $C$ is \emph{minimizing} if it minimizes $\F(\cdot\,;\Dk_2)$ among the microrotations in $\Dk_2$ which coincide with $C$ in $\Dk_2\setminus\overline{\Dk}_1$; this is the problem of Section~\ref{subsec:problem} with $\Omega=\Dk_1$, $D=\Dk_2$ and $B=\{a_1,\ldots,a_n\}$. By scaling the radii play no role. We write $J$ for the counterclockwise rotation by $\pi/2$ in the plane, so that $Je_j$ points from $S_{j-1}$ to $S_j$.

Minimality of cones is detected by the paired calibrations of Lawlor and Morgan. Let $(E_i)$ be a Caccioppoli partition of a bounded Lipschitz open set $U$ with values $x_i\in X_m$, let $\Gamma_{ik}=\partial^*E_i\cap\partial^*E_k\cap U$ and let $\nu_{ik}$ be the normal to $\Gamma_{ik}$ pointing from $E_i$ to $E_k$.

\begin{lemma}[Paired calibration \cite{LawlorMorgan}]\label{lem:paired}
If the vectors $V_i\in\R^2$ satisfy
\begin{equation}\label{eq:paired}
 |V_k-V_i|\le\gamma(x_i,x_k)\qquad\text{for all }i,k,
\end{equation}
then
\begin{equation}\label{eq:pairedflux}
 \sum_{i<k}\gamma(x_i,x_k)\HH^1(\Gamma_{ik})\ge\sum_i\int_{\partial U}\tr(\1_{E_i})\, V_i\cdot n_U\dd\HH^1 ,
\end{equation}
with equality if and only if
\begin{equation}\label{eq:saturation}
 V_k-V_i=\gamma(x_i,x_k)\,\nu_{ik}\qquad \HH^1\text{-a.e. on }\Gamma_{ik},\text{ for all }i,k.
\end{equation}
In particular a partition satisfying \eqref{eq:saturation} minimizes the energy among the partitions with the same values and the same trace on $\partial U$.
\end{lemma}

The inequality follows from $\gamma(x_i,x_k)\ge(V_k-V_i)\cdot\nu_{ik}$ and the divergence theorem applied to the constant fields $V_i$ on $E_i$. For an exterior datum as in Section~\ref{subsec:problem} one applies the lemma in $D$, where all competitors have the same trace.

\begin{definition}\label{def:reciprocal}
A cone with $n\ge3$ rays is \emph{balanced} if $\sum_{j=1}^n\gamma_je_j=0$. Its \emph{reciprocal polygon} is then the closed polygon with vertices $V_1,\ldots,V_n$ defined, up to translations, by
\begin{equation}\label{eq:reciprocal}
 V_j-V_{j-1}=\gamma_j\,Je_j,\qquad j=1,\ldots,n.
\end{equation}
\end{definition}

The balance condition is the closure of the polygon; the vertex $V_j$ corresponds to the sector $S_j$ and the edge from $V_{j-1}$ to $V_j$ to the ray $e_j$.

\begin{lemma}\label{lem:convex}
In a balanced cone with $n\ge3$ rays every opening $\alpha_j$ is smaller than $\pi$. The reciprocal polygon is strictly convex, with interior angle $\pi-\alpha_j$ at $V_j$, and the cone is its normal fan: $S_j$ is the set of the directions in which the support function of the polygon is attained at $V_j$.
\end{lemma}
\begin{proof}
If $\alpha_j\ge\pi$, all the rays lie in a closed half-plane; by balance, and since $\gamma_j>0$, they all lie on its boundary line, which is impossible for $n\ge3$ distinct rays. The oriented edges of the reciprocal polygon have directions $Je_j$, so that the polygon turns to the left by $\alpha_j\in(0,\pi)$ at $V_j$, and the total turning is $\sum_j\alpha_j=2\pi$. A closed polygon with these properties is strictly convex. Its outward normal on the edge from $V_{j-1}$ to $V_j$ is $-J(Je_j)=e_j$, which gives the last statement.
\end{proof}

\begin{figure}[ht]
\centering
\begin{tikzpicture}[scale=1.02,>=Stealth]
\begin{scope}
\fill[blue!10] (0,0)--(25:1.55) arc (25:120:1.55)--cycle;
\fill[orange!14] (0,0)--(120:1.55) arc (120:205:1.55)--cycle;
\fill[green!12] (0,0)--(205:1.55) arc (205:300:1.55)--cycle;
\fill[violet!10] (0,0)--(300:1.55) arc (300:385:1.55)--cycle;
\draw[gray] (0,0) circle (1.55);
\foreach \a/\l in {25/1,120/2,205/3,300/4}{\draw[thick] (0,0)--(\a:1.65) node[shift={(\a:.21)}] {$e_{\l}$};}
\node at (72:.95) {$S_1$};\node at (162:.95) {$S_2$};\node at (252:.95) {$S_3$};\node at (342:.95) {$S_4$};
\fill (0,0) circle(1.7pt);
\node at (0,-2.3) {junction};
\end{scope}
\begin{scope}[xshift=4.9cm]
\coordinate (v4) at (0.95,-.65);
\coordinate (v1) at ($(v4)+(115:1.8)$);
\coordinate (v2) at ($(v1)+(210:1.8)$);
\coordinate (v3) at ($(v2)+(295:1.8)$);
\fill[gray!9] (v4)--(v1)--(v2)--(v3)--cycle;
\draw[thick,->] (v4)--(v1) node[midway,right] {\scriptsize $\gamma_1$};
\draw[thick,->] (v1)--(v2) node[midway,above left] {\scriptsize $\gamma_2$};
\draw[thick,->] (v2)--(v3) node[midway,left] {\scriptsize $\gamma_3$};
\draw[thick,->] (v3)--(v4) node[midway,below right] {\scriptsize $\gamma_4$};
\draw[dashed,gray!85] (v1)--(v3) (v2)--(v4);
\foreach \v/\p in {1/above,2/left,3/below,4/right}{\fill (v\v) circle(1.7pt) node[\p=2pt] {$V_\v$};}
\node at (0,-2.3) {reciprocal polygon};
\end{scope}
\end{tikzpicture}
\caption{A balanced quadruple junction and its reciprocal polygon. The lengths of the edges are the tensions of the rays; the diagonals give the additional inequalities required for minimality.}\label{fig:reciprocal}
\end{figure}
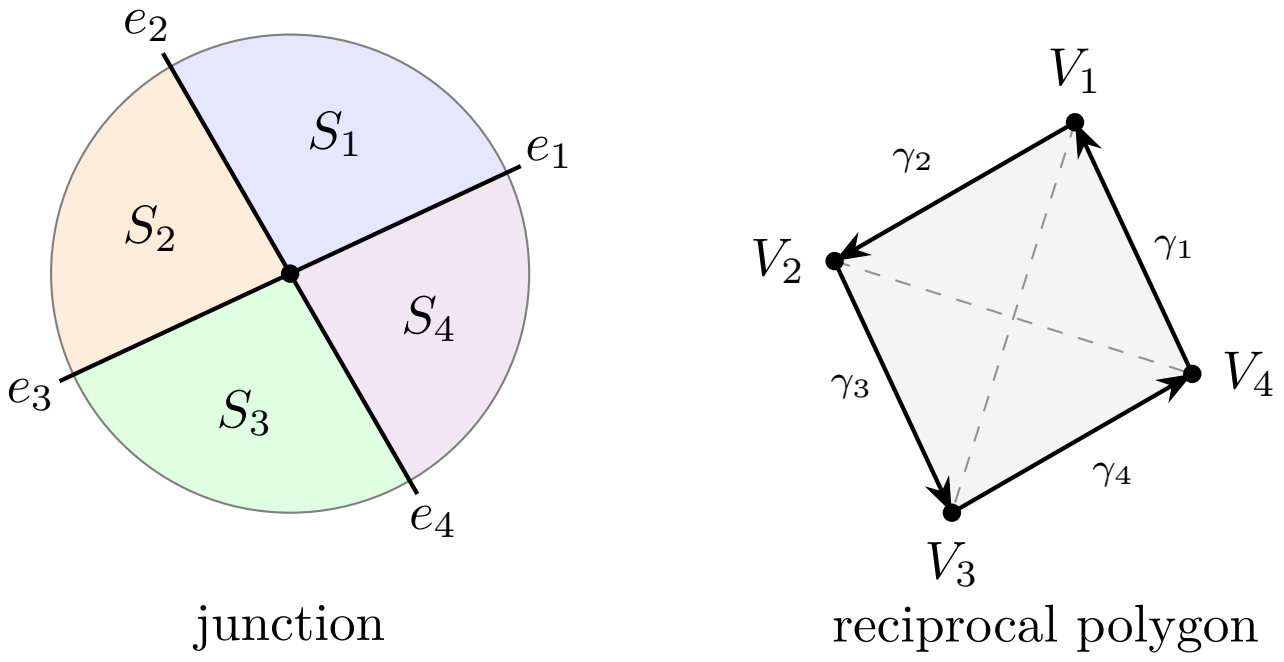

\begin{theorem}[Cone criterion]\label{thm:cones}
A cone with $n\ge3$ rays is minimizing among all microrotations with its own exterior datum if and only if it is balanced and its reciprocal polygon satisfies
\begin{equation}\label{eq:diag}
 |V_j-V_k|\le\gamma(a_j,a_k)\qquad\text{for all }j,k=1,\ldots,n.
\end{equation}
In that case the orientations $a_1,\ldots,a_n$ of the sectors are pairwise distinct.
\end{theorem}
\begin{proof}
Among the competitors with values in $\{a_1,\ldots,a_n\}$ the statement is classical; see \cite[Theorems~2.1 and~2.5]{LawlorMorgan} and \cite[Theorem~2.2]{Futer}. We sketch the argument, since the inequalities \eqref{eq:diag} are the basis of Section~\ref{sec:hilbert}.

\emph{Necessity.} Moving the vertex to $\varepsilon w$, with the endpoints of the rays fixed on $\partial\Dk_1$, changes the energy by $-\varepsilon\,w\cdot\sum_j\gamma_je_j+O(\varepsilon^2)$; hence the cone is balanced. Let now $S_k$ and $S_l$ be two non-adjacent sectors. The rays $e_{k+1},\ldots,e_l$ lying between them, and the complementary ones, span two angles whose sum is $2\pi-\alpha_k-\alpha_l<2\pi$; so one of the two blocks, say the first, spans an angle smaller than $\pi$. Let $F=\sum_{j=k+1}^l\gamma_je_j\ne0$ and $w=F/|F|$. Detach the block from the vertex: connect the endpoints of its rays on $\partial\Dk_1$ to the point $\varepsilon w$ instead of the origin, and join the origin to $\varepsilon w$ by a segment separating $a_k$ from $a_l$. Since $F$ is a positive combination of the rays of the block, $w$ belongs to the interior of their convex wedge. For sufficiently small $\varepsilon$ the displaced segments stay in that wedge, retain their cyclic order and do not cross the segment returning to the origin or the other rays. If $a_k=a_l$ the connecting segment merely separates two parts of the same phase and carries zero energy. The resulting partition is admissible and its energy differs from that of the cone by
\[
 \varepsilon\bigl(\gamma(a_k,a_l)-|F|\bigr)+O(\varepsilon^2).
\]
Thus $|F|\le\gamma(a_k,a_l)$, and $|F|=|V_l-V_k|$ by \eqref{eq:reciprocal}; the complementary block has resultant $-F$ and gives the same inequality. In particular $a_k\ne a_l$, because $F\ne0$. For adjacent sectors \eqref{eq:diag} is an equality.

\emph{Sufficiency.} Balance and \eqref{eq:diag} imply, as above, that the orientations are distinct. The vectors $V_j$, assigned to the orientations $a_j$, satisfy \eqref{eq:paired}, and \eqref{eq:saturation} holds along the rays by \eqref{eq:reciprocal}. Lemma~\ref{lem:paired} gives the minimality among partitions with values in $\{a_1,\ldots,a_n\}$.

\emph{Arbitrary microrotations.} By Theorem~\ref{thm:rounding}, applied with $B=\{a_1,\ldots,a_n\}$, the infimum of the energy among the microrotations with the exterior datum of the cone is attained by a Caccioppoli partition with values in $\{a_1,\ldots,a_n\}$. Hence minimality among such partitions is equivalent to minimality among all microrotations.
\end{proof}

Force balance alone does not imply minimality: the diagonal inequalities, which are invisible to the first variation with respect to translations of the vertex, account for all the splittings of the junction into two junctions. For $n=3$ there are no diagonals. The reciprocal polygon is the triangle with sides $\gamma(a_1,a_2)$, $\gamma(a_2,a_3)$, $\gamma(a_3,a_1)$, which exists and is nondegenerate by the strict triangle inequality, and the openings satisfy the Herring--Young relations
\begin{equation}\label{eq:Lami}
 \frac{\gamma(a_2,a_3)}{\sin\alpha_1}=\frac{\gamma(a_3,a_1)}{\sin\alpha_2}=\frac{\gamma(a_1,a_2)}{\sin\alpha_3}.
\end{equation}
Thus three distinct orientations determine exactly one triple junction, up to rigid motions and reflections. In contrast, for $n\ge4$ balanced cones with given tensions on the rays have openings varying in a continuous family, and minimality is encoded in the bounds on the diagonals.

\begin{corollary}\label{cor:convexgrain}
Let $u$ be a minimizer in $\A$. Every grain of $u$, in its open representative locally in $\Omega$, is locally convex at each of its boundary points in $\Omega$, and the orientations of the sectors at each junction are pairwise distinct.
\end{corollary}
\begin{proof}
At a regular point of the network the grain is locally a half-disk. At a junction, by Theorem~\ref{thm:regularity}, Theorem~\ref{thm:cones} and Lemma~\ref{lem:convex}, each orientation occupies at most one sector, whose opening is smaller than $\pi$.
\end{proof}

Together with Corollary~\ref{cor:noislands}, this describes the grains of a minimizer: they are locally convex polygons in $\Omega$, and each of them reaches the exterior region.

\subsection{Extension of calibrations to all orientations}
Theorem~\ref{thm:rounding} shows that a partition calibrated by Lemma~\ref{lem:paired} minimizes among all microrotations. The same random projection extends the calibration itself.

\begin{proposition}\label{prop:circle-extension}
Assume \eqref{hyp:G} and let $B\subset X_m$ be a nonempty finite set. Every map $V:B\to\R^2$ such that
\[
 |V(a)-V(b)|\le\gamma(a,b)\qquad\text{for all }a,b\in B
\]
has an extension $\widetilde V:X_m\to\R^2$ which is Lipschitz with respect to $d_m$ and has the same metric inequality on $X_m$. If $G$ is strictly concave,
\[
 |\widetilde V(x)-\widetilde V(y)|<\gamma(x,y)
 \qquad\text{whenever }x\ne y\text{ and }\{x,y\}\not\subset B.
\]
Moreover, for every $u\in\M(U)$ with finite energy in a bounded Lipschitz open set $U$,
\begin{equation}\label{eq:flux-micro}
 \F(u;U)\ge\int_{\partial U}\widetilde V(\tr u)\cdot n_U\dd\HH^1 ,
\end{equation}
with equality for the $B$-valued partitions satisfying \eqref{eq:saturation}.
\end{proposition}
\begin{proof}
If $B$ is a singleton take the constant extension. Otherwise let $P_t$ be the random projection onto $B$ and define
\[
 \widetilde V(x)=\E\,V(P_tx).
\]
Since $P_t$ fixes $B$ this is an extension, and on each arc between consecutive points of $B$ it is the affine interpolation, in the angular coordinate, of the values at the endpoints; in particular it is Lipschitz. Using the same projection for two points we obtain
\[
 |\widetilde V(x)-\widetilde V(y)|
 \le\E\,|V(P_tx)-V(P_ty)|
 \le\E\,\gamma(P_tx,P_ty)
 \le\gamma(x,y),
\]
and the last inequality is strict in the cases described in Lemma~\ref{lem:round}. For $u\in\M(U)$, the chain rule for Lipschitz functions and the divergence theorem give
\[
 \F(u;U)
 \ge\int_{J_u}
 \bigl(\widetilde V(u^+)-\widetilde V(u^-)\bigr)\cdot\nu_u\dd\HH^1
 =\int_{\partial U}\widetilde V(\tr u)\cdot n_U\dd\HH^1 ,
\]
and equality holds under \eqref{eq:saturation}. Note that $\HH^1(J_u)$ may be infinite.
\end{proof}

The proposition gives a positive answer for concave angular tensions to the calibration problem in \cite[Question~2.8]{Futer}, even when infinitely many additional orientations are allowed. The general assertion (\cite[Conjecture~2.5]{Futer}) fails for some finite tension matrices, as shown by \cite[Theorem~4.6]{Futer}.

\subsection{Uniqueness of minimizing cones}
A calibration gives more than minimality: its equality case determines the minimizer.
\begin{lemma}\label{lem:potential}
Let $U$ be a convex open set and let $v\in\BV(U;\R^2)$ take finitely many values $V_1,\ldots,V_n$, each on a set of positive measure. If at $\HH^1$-almost every jump point the matrix $(v^+-v^-)\otimes\nu_v$ is symmetric and positive semidefinite, then $v=\nabla h$ almost everywhere for a convex Lipschitz function $h$, and there are constants $c_i$ such that
\begin{equation}\label{eq:maxaffine}
 h(x)=\max_i\{V_i\cdot x+c_i\}.
\end{equation}
\end{lemma}
\begin{proof}
Since $v$ is finite-valued and belongs to $\BV$, its derivative is purely jump, namely
\[
Dv=(v^+-v^-)\otimes\nu_v\,\HH^1\llcorner J_v.
\]
By assumption, $Dv$ is a symmetric matrix-valued measure, so that $v^+-v^- = \lambda \nu_v$ and, hence,
\[
\partial_1v_2=\partial_2v_1
\qquad\text{in }\mathcal D'(U).
\]
Since $U$ is convex, the Poincar\'e lemma implies that $v=\nabla h$ for some Lipschitz function $h$. Moreover, $D^2h=Dv$ is a positive semidefinite matrix-valued measure, and hence $h$ is convex.
	
For each $i$, let $x_i$ be a point of differentiability of $h$ such that $\nabla h(x_i)=V_i$, and set
\[
c_i=h(x_i)-V_i\cdot x_i.
\]
By convexity of $h$,
\begin{equation}\label{eq:supporting-affine}
h(x)\ge V_i\cdot x+c_i
\qquad\text{for every }x\in U.
\end{equation}
We claim that $c_i$ is independent of the choice of $x_i$. Indeed, if $y$ is another point of differentiability of $h$ with $\nabla h(y)=V_i$, the two supporting inequalities
\[
h(y)\ge h(x_i)+V_i\cdot(y-x_i) \quad \text{and} \quad
h(x_i)\ge h(y)+V_i\cdot(x_i-y)
\]
imply that
\[
h(y)-V_i\cdot y=h(x_i)-V_i\cdot x_i=c_i.
\]
Since $\nabla h$ takes values in $\{V_1,\ldots,V_n\}$ almost everywhere, for almost every $x\in U$ there exists $i$ such that $h(x)=V_i\cdot x+c_i$.
Together with \eqref{eq:supporting-affine}, this yields
\[
h(x)=\max_{1\le i\le n}\{V_i\cdot x+c_i\}
\]
almost everywhere, and hence everywhere by continuity.
\end{proof}

In particular, the phase corresponding to $V_i$
coincides, up to a negligible set, with the convex cell
\[
U\cap\bigcap_{j\ne i}
\{x:(V_i-V_j)\cdot x\ge c_j-c_i\}.
\]
Thus, once the vectors $V_i$ are prescribed,
the partition is entirely determined by the
constants $c_i$, up to a common additive constant.

\begin{proposition}\label{prop:uniquecone}
Let $C$ be a minimizing cone with at least three rays, translated so that its vertex is a point $p\in\Dk_1$. Then $C$ is the unique minimizer of $\F(\cdot\,;\Dk_2)$ among the microrotations which coincide with $C$ in $\Dk_2\setminus\overline\Dk_1$.
\end{proposition}
\begin{proof}
By Theorem~\ref{thm:cones} the cone is calibrated in $\Dk_2$ by its reciprocal polygon. Let $u$ be a minimizer. By Theorem~\ref{thm:rounding}, $u$ takes values in $\{a_1,\ldots,a_n\}$, and it attains equality in \eqref{eq:pairedflux}. Define $v=V_j$ on $\{u=a_j\}$. By \eqref{eq:saturation} its jump derivative is a nonnegative multiple of $\nu\otimes\nu$, and Lemma~\ref{lem:potential} gives a convex function $h$ of the form \eqref{eq:maxaffine} with $\nabla h=v$. In $\Dk_2\setminus\overline\Dk_1$ all the sectors are present, and by continuity of $h$ the affine functions of two consecutive sectors $S_{j-1},S_j$ coincide on the ray $p+\R_+e_j$ outside $\Dk_1$. Since $(V_j-V_{j-1})\cdot e_j=0$, this gives $c_{j-1}+V_{j-1}\cdot p=c_j+V_j\cdot p$ for every $j$. Hence all these numbers are equal to a constant $c$, and
\[
 h(x)=c+\max_jV_j\cdot(x-p).
\]
The gradient of $h$ is constant on the sectors of the normal fan of the reciprocal polygon centred at $p$, that is, of $C$. Since the vectors $V_j$ are distinct, $u$ is determined by $v$, and $u=C$.
\end{proof}

The two-sector case consists of a straight interface (by comparison with a chord) and has the same uniqueness property by the scalar calibration of Section~\ref{sec:bicrystal}.

\section{Hilbertian tensions and multiplicity of junctions}\label{sec:hilbert}
In this section we relate the number of sectors of a junction to the tension as a metric on $X_m$. For the results on junctions we keep the assumptions of Section~\ref{sec:cones}; the statements on metrics are independent of them.

\subsection{Hilbertian and strictly Hilbertian metrics}
\begin{definition}
A metric $\gamma$ on a set $X$ is \emph{Hilbertian} if there is a map $\iota$ from $X$ to a real Hilbert space $\mathscr H$ such that $\|\iota(a)-\iota(b)\|=\gamma(a,b)$ for all $a,b\in X$. A symmetric kernel $K$ on $X$, vanishing on the diagonal, is \emph{conditionally negative definite} if
\begin{equation}\label{eq:CND}
 \sum_{i,j=1}^N\omega_i\omega_jK(x_i,x_j)\le0
\end{equation}
for all $x_1,\ldots,x_N\in X$ and all $\omega\in\R^N$ with $\sum_i\omega_i=0$. It is \emph{strictly} so if the inequality is strict whenever the points are pairwise distinct and $\omega\ne0$; if $\gamma^2$ is strictly conditionally negative definite we say that the metric $\gamma$ is \emph{strictly Hilbertian}.
\end{definition}

By Schoenberg's theorem \cite{Schoenberg}, $\gamma$ is Hilbertian if and only if $\gamma^2$ is conditionally negative definite. The identity
\begin{equation}\label{eq:stress}
 \Bigl\|\sum_i\omega_i w_i\Bigr\|^2=-\frac12\sum_{i,j}\omega_i\omega_j\|w_i-w_j\|^2,\qquad \sum_i\omega_i=0,
\end{equation}
for points $w_i=\iota(x_i)$ of a Hilbert space, shows that $\gamma$ is strictly Hilbertian if and only if it is Hilbertian and the images of any finite set of distinct points are affinely independent.

\begin{example}[Powers]\label{ex:powers}
(a) The tension $s_m^p$, $0<p\le1$, is Hilbertian, and strictly Hilbertian if $p<1$. Indeed $s_m$ is a multiple of the Euclidean distance of the images under $q_m$, and by \cite{Schoenberg} the metric $|x-y|^p$ on a Euclidean space is Hilbertian for $0<p\le1$; for $p<1$ the strictness follows from the representation $\rho^{p}=c_p\int_0^\infty(1-\e^{-s\rho})s^{-1-p}\dd s$ with $\rho=|x_i-x_j|^2$, and from the strict positive definiteness of the Gaussian kernels on distinct points.

(b) The tension $d_m^p$, $0<p\le1$, is Hilbertian if and only if $p\le1/2$, and strictly Hilbertian if $p<1/2$. Indeed, let $I_x=\{z\in X_m:d_m(x,z)<\thm/2\}$. The symmetric difference $I_x\triangle I_y$ has length $2d_m(x,y)$, so that $x\mapsto2^{-1/2}\1_{I_x}\in L^2(X_m)$ is an isometric embedding of $\sqrt{d_m}$; the sufficiency then follows from (a) applied in this Hilbert space. For the necessity take the four equally spaced orientations $[R_{j\thm/2}]$, $j=0,\ldots,3$, with coefficients $(1,-1,1,-1)$: the quadratic form \eqref{eq:CND} of $d_m^{2p}$ is $4\thm^{2p}-8(\thm/2)^{2p}$, which is positive if $p>1/2$ and vanishes if $p=1/2$.
\end{example}

\begin{remark}[Comparison with threshold dynamics]
Conditional negative definiteness of the matrix of the surface tensions is the condition used in the analysis of multiphase threshold dynamics \cite{EO}; it corresponds to the Hilbertianity of $\sqrt\gamma$, and it is the condition usually called negative type. Here the condition is on $\gamma^2$, because calibrations compare tensions with Euclidean lengths. The latter condition is stronger: if $\gamma$ is Hilbertian so is $\sqrt\gamma$, by Example~\ref{ex:powers}(a), but not conversely.
\end{remark}

\subsection{Rigidity of the reciprocal polygon}
We use Fenchel's theorem in its polygonal form \cite{Fenchel,Milnor}: the sum of the exterior angles of a closed polygon in a Euclidean space is at least $2\pi$, and if it is equal to $2\pi$ and all the exterior angles are smaller than $\pi$, the polygon is planar and convex. The statement holds in a Hilbert space, since a polygon spans a finite-dimensional subspace.

\begin{theorem}[Rigidity]\label{thm:rigidity}
Let $C$ be a minimizing cone with orientations $a_1,\ldots,a_n$, $n\ge3$, and assume that $\gamma$ is Hilbertian on $\{a_1,\ldots,a_n\}$, with embedding $\iota$. If $V_1,\ldots,V_n$ are the vertices of the reciprocal polygon and $w_j=\iota(a_j)$, then
\begin{equation}\label{eq:isometric}
 |V_j-V_k|=\gamma(a_j,a_k)=\|w_j-w_k\|\qquad\text{for all }j,k.
\end{equation}
In particular $w_1,\ldots,w_n$ are the vertices, in this order, of a planar strictly convex polygon. Conversely, if the points $w_j$ are the vertices of a planar strictly convex polygon in this cyclic order, the normal fan of the polygon is a minimizing cone.
\end{theorem}
\begin{proof}
For $n=3$ the two triangles have the same sides. Let $n\ge4$. For each $j$ the triangles with vertices $V_{j-1},V_j,V_{j+1}$ and $w_{j-1},w_j,w_{j+1}$ have the two sides at the middle vertex of equal lengths, by \eqref{eq:reciprocal}, and the third side of the latter is not shorter, by \eqref{eq:diag}. Hence the interior angle at $w_j$ is not smaller than the one at $V_j$, and the exterior angles satisfy
\[
 \kappa_j(w)\le\kappa_j(V)<\pi .
\]
The reciprocal polygon is strictly convex, with total curvature $2\pi$. By Fenchel's theorem,
\[
 2\pi\le\sum_j\kappa_j(w)\le\sum_j\kappa_j(V)=2\pi .
\]
Therefore $\kappa_j(w)=\kappa_j(V)$ for every $j$, and the polygon with vertices $w_j$ is planar and convex. A planar convex polygon is determined, up to congruence, by the lengths of its sides and its exterior angles, and \eqref{eq:isometric} follows. Conversely, if the polygon with vertices $w_j$ is planar and strictly convex, its normal fan is a balanced cone with reciprocal polygon congruent to it; then \eqref{eq:diag} holds with equality and Theorem~\ref{thm:cones} applies.
\end{proof}

\begin{remark}
For $n=4$ the rigidity has a direct proof. The diagonals of the strictly convex quadrilateral $V_1V_2V_3V_4$ intersect, which gives a relation $\sum_j\omega_jV_j=0$ with $\sum_j\omega_j=0$ and $\omega_1,\omega_3>0>\omega_2,\omega_4$. Applying \eqref{eq:stress} to the points $V_j$ and to the points $w_j$, whose sides have the same lengths, we find
\[
 0\le\Bigl\|\sum_j\omega_jw_j\Bigr\|^2
 =-\omega_1\omega_3\bigl(\gamma(a_1,a_3)^2-|V_1-V_3|^2\bigr)
  -\omega_2\omega_4\bigl(\gamma(a_2,a_4)^2-|V_2-V_4|^2\bigr)\le0 ,
\]
so that both diagonal inequalities are equalities. This is a particular case of the rigidity of convex polygons with cables and struts \cite{Connelly}.
\end{remark}

\begin{remark}
If $\gamma$ is Hilbertian on $X_m$, a paired calibration on a subset can also be extended to $X_m$ by Kirszbraun's theorem \cite{Kirszbraun}, applied to the $1$-Lipschitz map $\iota(x)\mapsto V(x)$. This is an alternative to Proposition~\ref{prop:circle-extension} which uses the Hilbert structure instead of the concavity of the tension.
\end{remark}

\begin{corollary}\label{cor:triple}
If $\gamma$ is strictly Hilbertian, every junction in $\Omega$ of every minimizer in $\A$ is triple. More generally, the same holds if $\gamma$ is Hilbertian and no four points of $\iota(B)$ are coplanar.
\end{corollary}
\begin{proof}
If $n\ge4$ orientations occurred at a junction, by Theorem~\ref{thm:cones} they are distinct and,  by Theorem~\ref{thm:regularity} and Theorem~\ref{thm:rigidity}, their images under $\iota$ would lie in a two-dimensional affine plane.
\end{proof}

By Example~\ref{ex:powers}, the corollary applies to the tensions $s_m^p$ with $0<p<1$ and $d_m^p$ with $0<p<1/2$. For Hilbertian tensions which are analytic functions of the chord $s_m$, triple junctions are at least generic.

\begin{corollary}[Generic triple junctions]\label{cor:generic}
Let $\gamma=g(s_m)$ be Hilbertian, where $g:[0,2/m]\to[0,\infty)$ is continuous, strictly concave and nondecreasing, $g(0)=0$, and $g$ is real analytic in a neighbourhood of $(0,2/m]$. For each $N$ there is an open dense set of full measure in the space of $N$-tuples of distinct orientations such that, if $B$ belongs to this set, all the junctions in $\Omega$ of the minimizers in $\A$ are triple.
\end{corollary}

\begin{proof}
The assertion is immediate for $N\le3$.
Assume $N\ge4$ and consider four distinct orientations $a_1,\ldots,a_4$, with angular
coordinates $\alpha_1,\ldots,\alpha_4$.
Set $w_i=\iota(a_i)$ and let $M$ be the Gram matrix of the vectors $w_i-w_1$, $i=2,3,4$.
By polarization,
\[
M_{ij}=\frac12\bigl(
\gamma(a_1,a_i)^2+\gamma(a_1,a_j)^2
-\gamma(a_i,a_j)^2\bigr),
\qquad i,j=2,3,4.
\]
Thus the function
\[
\Delta(\alpha_1,\ldots,\alpha_4)=\det M
\]
vanishes if and only if $w_1,\ldots,w_4$
are coplanar. Since
\[
s_m(a_i,a_j)=\frac2m
\left|\sin\frac{m(\alpha_i-\alpha_j)}2\right|,
\]
and $g$ is analytic away from the origin,
$\Delta$ is analytic on the space of quadruples
of distinct orientations.
We claim that $\Delta$ is not identically zero
on any connected component of this space.
Indeed, choose four equally spaced orientations
in the prescribed cyclic order, and set
\[
L=g(\sqrt2/m),\qquad D_0=g(2/m).
\]
The distances between their images are $L$ for
consecutive points and $D_0$ for opposite points.
After relabelling $a_2,a_3,a_4$ in cyclic order,
which leaves $\det M$ unchanged, we obtain
\[
M= \begin{pmatrix}
		L^2 & D_0^2/2 & L^2-D_0^2/2\\
		D_0^2/2 & D_0^2 & D_0^2/2\\
		L^2-D_0^2/2 & D_0^2/2 & L^2
	\end{pmatrix},
\]
and
\[
\Delta=D_0^4\left(L^2-\frac{D_0^2}{2}\right)>0,
\]
where the positivity follows from the strict
concavity of $g$ and the condition $g(0)=0$,
which yield $D_0<\sqrt2\,L$.
	
Now consider the configuration space
\[
\mathcal C_N=
\bigl\{(a_1,\ldots,a_N)\in X_m^N:
a_i\ne a_j\text{ for }i\ne j\bigr\}.
\]
For each quadruple of indices, the corresponding Gram determinant defines an analytic function
on $\mathcal C_N$, which is not identically zero on any of its connected components.
Indeed, each component corresponds to a cyclic
order of the $N$ orientations, and the equally
spaced configuration of the chosen quadruple
can be completed to an $N$-tuple with that order
by placing the remaining orientations in the
intervening arcs.
	
The zero set of each of these analytic functions
is therefore relatively closed, has empty interior
and has measure zero.
Taking the intersection of their complements over
all quadruples of indices, we obtain an open dense
subset of full measure in $\mathcal C_N$ on which
no four images under $\iota$ are coplanar.
The conclusion follows from
Corollary~\ref{cor:triple}.
\end{proof}

Genericity of triple junctions has also been established in a different partition problem in \cite[Theorem~1.1]{LMNS}, using the complex structure (hence, the harmonicity) associated with the Hopf differential; here it is governed by the affine geometry of the Hilbert configuration of the prescribed orientations.

\subsection{Stable quadruple junctions}
For non-Hilbertian tensions the diagonal inequalities \eqref{eq:diag} can be strict, and junctions of higher order are stable.

\begin{proposition}[Persistence]\label{prop:persistence}
Let $C$ be a balanced cone with four sectors, distinct orientations and strict inequalities on both diagonals of its reciprocal polygon. Then, for all the data in a neighbourhood of those of $C$, namely the four orientations in $X_m$ and the four points of $\partial\Dk_1$ at which the exterior datum changes orientation, the unique minimizer with the corresponding exterior traces, counting boundary jumps, is a quadruple junction in $\Dk_1$.
\end{proposition}
\begin{proof}
Let $y_1,\ldots,y_4\in\partial\Dk_1$ be the endpoints of the rays of $C$ and $\gamma_1,\ldots,\gamma_4$ their tensions. The function
\[
 \Psi(z)=\sum_{j=1}^4\gamma_j|z-y_j|
\]
has a critical point at $z=0$, by balance, with Hessian $\sum_j\gamma_j(I-e_j\otimes e_j)$, which is positive definite. By the implicit function theorem, for nearby endpoints and tensions $\Psi$ has a critical point $z$ near the origin, depending continuously on the data; the tensions depend continuously on the orientations. The star with vertex $z$ and endpoints $y_j$ is balanced, its rays are in the same cyclic order, and its reciprocal polygon depends continuously on the data, so that the diagonal inequalities remain strict. Take as exterior datum the continuation of the star outside $\Dk_1$; it realizes precisely the prescribed trace from the exterior on the circle. By Theorem~\ref{thm:cones} the star is minimizing, and by Proposition~\ref{prop:uniquecone} it is the unique minimizer. The same conclusion holds for any other exterior datum with the same exterior trace on the circle, since the comparison depends only on the interior energy and the boundary-jump term.
\end{proof}

The simplest example is the \emph{symmetric cross}: the cone with four orthogonal rays whose consecutive sectors carry the equally spaced orientations
\begin{equation}\label{eq:cross-classes}
 b_j=[R_{j\thm/2}],\qquad j=0,1,2,3 .
\end{equation}
The tensions of the rays are equal to $G(\thm/2)$ and the two pairs of opposite sectors have misorientation $\thm$. The cross is balanced and its reciprocal polygon is a square of side $G(\thm/2)$. By Theorem~\ref{thm:cones} the cross is minimizing if and only if $G(\thm)\ge\sqrt2\,G(\thm/2)$, and the diagonal inequalities are strict, in which case we say that the cross is \emph{strictly stable}, if and only if
\begin{equation}\label{eq:cross}
 G(\thm)>\sqrt2\,G(\thm/2).
\end{equation}
By Theorem~\ref{thm:rigidity}, a tension satisfying \eqref{eq:cross} is not Hilbertian. For $G(t)=t^p$ condition \eqref{eq:cross} holds if and only if $p>1/2$, for every $m$: the powers $d_m^p$ with $1/2<p<1$ are strictly concave tensions with stable quadruple junctions. For $p=1/2$ the cross is minimizing, with equality on the diagonals, in agreement with Example~\ref{ex:powers}(b): Hilbertianity alone does not exclude quadruple junctions.

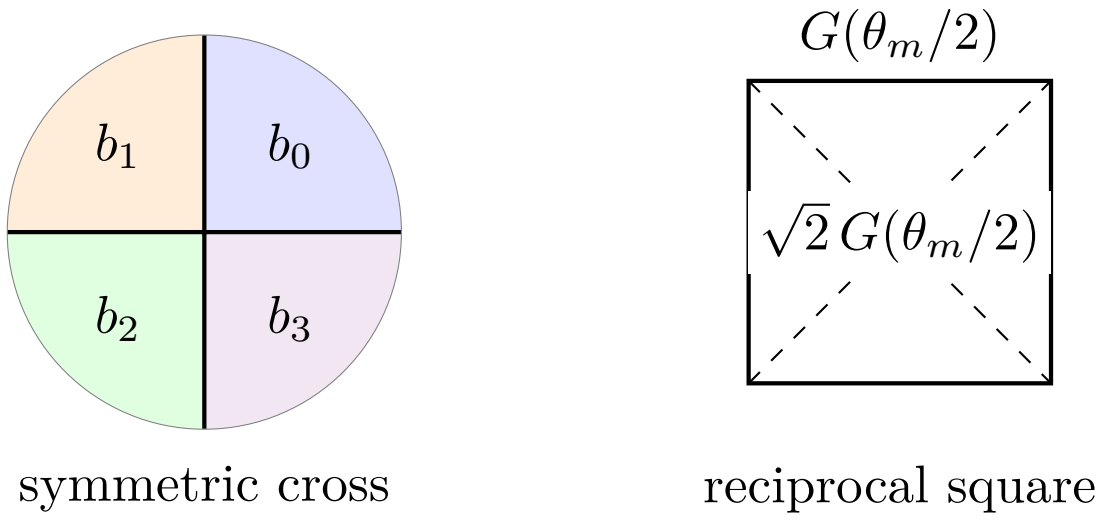
\begin{figure}[ht]
\centering
\begin{tikzpicture}[x=1cm,y=1cm]
\begin{scope}
\draw[gray] (0,0) circle (1.3);
\fill[blue!12] (0,0)--(0:1.3) arc (0:90:1.3)--cycle;
\fill[orange!15] (0,0)--(90:1.3) arc (90:180:1.3)--cycle;
\fill[green!12] (0,0)--(180:1.3) arc (180:270:1.3)--cycle;
\fill[violet!10] (0,0)--(270:1.3) arc (270:360:1.3)--cycle;
\draw[thick] (-1.3,0)--(1.3,0) (0,-1.3)--(0,1.3);
\node at (.57,.57) {$b_0$};\node at (-.57,.57) {$b_1$};\node at (-.57,-.57) {$b_2$};\node at (.57,-.57) {$b_3$};
\node at (0,-1.7) {symmetric cross};
\end{scope}
\begin{scope}[xshift=4.6cm]
\draw[thick] (-1,-1) rectangle (1,1);
\draw[dashed] (-1,-1)--(1,1) (-1,1)--(1,-1);
\node[above] at (0,1) {$G(\thm/2)$};
\node[fill=white,inner sep=2pt] at (0,0) {$\sqrt2\,G(\thm/2)$};
\node at (0,-1.7) {reciprocal square};
\end{scope}
\end{tikzpicture}
\caption{The symmetric cross of the orientations \eqref{eq:cross-classes}. It is strictly stable if and only if the diagonal of the reciprocal square is shorter than the tension $G(\thm)$ of the opposite orientations.}\label{fig:cross}
\end{figure}

\subsection{Read--Shockley tensions on \texorpdfstring{$X_m$}{Xm}}
We now compare the three Read--Shockley laws \eqref{eq:quotient-laws}
by elementary tests of Hilbertianity and the criterion for the symmetric cross.
Let
\begin{equation}\label{eq:quotient-threshold}
 A^d_m=\log\thm+(1+\sqrt2)\log2,\qquad
 A_m^*=\frac{\sigma_m\log\sigma_m-\sqrt2\,\varrho_m\log\varrho_m}
 {\sigma_m-\sqrt2\,\varrho_m}\quad(m\ge2),
\end{equation}
where $\sigma_m=2\sin(\thm/2)$ and $\varrho_m=2\sin(\thm/4)$.

\begin{theorem}[Read--Shockley tensions]\label{thm:RS}
Let $m\ge1$.
\begin{enumerate}
 \item[\textup{(i)}] \emph{Scaled chord.} For $A\ge1+\log(2/m)$ the tension $\gamma^s_A=g_A(s_m)$ is strictly Hilbertian. Consequently, for every finite exterior datum, all the junctions in $\Omega$ of its minimizers are triple.
 \item[\textup{(ii)}] \emph{Minimal chord.} Let $m\ge2$. For $A>1+\log\sigma_m$ the tension $\gamma^r_A=g_A(r_m)$ is not Hilbertian. In the full range $A\ge1+\log\sigma_m$, the symmetric cross is strictly stable for $\gamma^r_A$ if and only if $A>A_m^*$.
 \item[\textup{(iii)}] \emph{Angular law.}
 For $A>1+\log\thm$ the tension $\gamma^d_A=g_A(d_m)$
 is not Hilbertian.
 In the full range $A\ge1+\log\thm$, the symmetric cross
 is strictly stable if and only if $A>A^d_m$.
\end{enumerate}
In cases \textup{(ii)} and \textup{(iii)} the cross minimizes if and only if $A\ge A_m^*$ and $A\ge A_m^d$, respectively, and is then unique for its exterior datum among all microrotations. When the inequalities are strict, quadruple junctions occur for an open set of data, by Proposition~\ref{prop:persistence}.
\end{theorem}

For $m=1$ the minimal and the scaled chord coincide, and \textup{(i)} applies to both. 
The thresholds satisfy $A_m^d>1+\log\thm$ and $A_m^*>1+\log\sigma_m$, the latter because $\rho<\sqrt2(1+\log\rho)$ for $\rho=\sigma_m/\varrho_m\in(\sqrt2,2)$; hence they lie in the interior of the ranges \eqref{eq:ranges}. Their values for the crystallographic symmetries are collected in Table~\ref{tab:symmetry-thresholds}.

\begin{table}[ht]
\centering
\begin{tabular}{c|c|c|c}
 Symmetry & Maximal misorientation $\thm$ & $A_m^*$ (minimal chord) & $A_m^d$ (angular) \\ \hline
 $m=1$ & $180^\circ$ & -- & $2.8181$ \\
 $m=2$ & $90^\circ$ & $2.3493$ & $2.1250$ \\
 $m=3$ & $60^\circ$ & $1.7990$ & $1.7195$ \\
 $m=4$ & $45^\circ$ & $1.4734$ & $1.4318$ \\
 $m=6$ & $30^\circ$ & $1.0439$ & $1.0264$
\end{tabular}

\vspace{.2cm}

\caption{Thresholds for the strict stability of the symmetric cross for the minimal-chord and the angular Read--Shockley law. The scaled-chord law has only triple junctions for every $m$.}\label{tab:symmetry-thresholds}
\end{table}

\begin{proof}[Proof of Theorem~\ref{thm:RS}]
We use the elementary fact that the pointwise powers of a Gram kernel are positive semidefinite: if $P(a,b)=\langle v_a,v_b\rangle$, then
\[
 P(a,b)^n=\langle v_a^{\otimes n},v_b^{\otimes n}\rangle
 \qquad(n\ge1).
\]
We also recall the power series, valid for $|z|<1$,
\begin{equation}\label{eq:RS-log-series}
 \ell(z):=-\log(1-z)=\sum_{n=1}^{\infty}\frac{z^n}{n},
 \qquad
 \ell(z)^2=2\sum_{n=1}^{\infty}\frac{H_{n-1}}n z^n,
\end{equation}
where $H_k=\sum_{j=1}^k j^{-1}$ and $H_0=0$.
The second identity follows by summing
$1/(j(n-j))=(1/j+1/(n-j))/n$.

\smallskip
\noindent\textup{(i)} We prove the strict Hilbertianity of the scaled chord law.
Consider the Gram kernel
\[
 P(a,b)=\frac{1+q_m(a)\cdot q_m(b)}{2}.
\]
In fact, $P(a,b)$ is the scalar product of the vectors
$2^{-1/2}(1,q_m(a))$ and $2^{-1/2}(1,q_m(b))$ in $\R^3$.
Moreover, $0\le P\le1$, and $P(a,b)=1$ if and only if $a=b$. By
\eqref{eq:quotient-scaled-chord},
\[
 s_m(a,b)=\frac2m\sqrt{1-P(a,b)}.
\]
Let $C=A-\log(2/m)\ge1$. Writing $p=P(a,b)$, we have
\[
 (\gamma^s_A(a,b))^2
 =\frac4{m^2}(1-p)\left(C+\frac12\ell(p)\right)^2.
\]
By \eqref{eq:RS-log-series},
\begin{equation}\label{eq:RS-scaled-series}
 (1-p)\left(C+\frac12\ell(p)\right)^2
 =C^2-\sum_{n=1}^{\infty}c_np^n,
\end{equation}
with
\[
 c_1=C(C-1),\qquad
 c_n=\frac{C+(H_{n-2}-1)/2}{n(n-1)}
 \quad(n\ge2).
\]
In particular $c_1\ge0$ and $c_n>0$ for every $n\ge2$.
Since the left-hand side of \eqref{eq:RS-scaled-series}
tends to zero as $p\uparrow1$, monotone convergence gives
$\sum_{n\ge1}c_n=C^2$; the identity thus extends to $p=1$
by continuity.

Let $a_1,\ldots,a_N$ be distinct orientations and
$\omega\in\R^N$ satisfy $\sum_i\omega_i=0$. We obtain
\[
 \sum_{i,j}\omega_i\omega_j(\gamma^s_A(a_i,a_j))^2
 =-\frac4{m^2}\sum_{n=1}^{\infty}c_n
 \sum_{i,j}\omega_i\omega_jP(a_i,a_j)^n.
\]
Each inner sum is nonnegative, since
\[
\sum_{i,j}\omega_i\omega_j P(a_i,a_j)^n
=\left\|\sum_i\omega_i v_i^{\otimes n}\right\|^2,
\qquad
v_i=\frac{(1,q_m(a_i))}{\sqrt2}.
\]
Moreover, 
since $P(a_i,a_j)<1$ for $i\ne j$,
\[
 \lim_{n\to\infty}\sum_{i,j}\omega_i\omega_jP(a_i,a_j)^n
 =\sum_i\omega_i^2.
\]
Thus the preceding quadratic form is strictly negative if
$\omega\ne0$. By Schoenberg's theorem and the strictness in \eqref{eq:CND},
the tension $\gamma^s_A$ is strictly Hilbertian.
Corollary~\ref{cor:triple} yields the assertion on junctions.

\smallskip
\noindent\textup{(ii)} We first give a simple obstruction to Hilbertianity,
which will also be used in \textup{(iii)}.
If $\gamma=\Gamma(d_m)$ is Hilbertian and $K=\Gamma^2$, apply
\eqref{eq:CND} to the four orientations with coordinates
$0,\varepsilon,\thm,\thm+\varepsilon$, where $0<\varepsilon<\thm$,
and coefficients $(1,-1,1,-1)$. Their squared tensions yield
\begin{equation}\label{eq:RS-fourpoint}
 0\ge 4\bigl(K(\thm)-K(\thm-\varepsilon)-K(\varepsilon)\bigr).
\end{equation}
In particular, $\gamma$ cannot be Hilbertian if
$K(t)=o(t)$ as $t\downarrow0$ and the left derivative
$K'(\thm)$ is positive.

For the minimal-chord law, $K(t)=g_A(2\sin(t/2))^2=o(t)$
at the origin, while
\[
 K'(\thm)
 =2g_A(\sigma_m)(A-1-\log\sigma_m)\cos(\thm/2)>0
\]
for $m\ge2$ and $A>1+\log\sigma_m$.
This proves the failure of Hilbertianity in this range.
The criterion \eqref{eq:cross} for strict stability of the cross
reads
\[
 g_A(\sigma_m)>\sqrt2\,g_A(\varrho_m).
\]
Since $\sigma_m/\varrho_m=2\cos(\thm/4)>\sqrt2$
for $m\ge2$, this is equivalent to $A>A_m^*$.

\smallskip

\noindent\textup{(iii)} For the angular law,
$K(t)=g_A(t)^2=o(t)$ at the origin and
\[
K'(\thm)=2g_A(\thm)(A-1-\log\thm)>0
\]
if $A>1+\log\thm$; hence \eqref{eq:RS-fourpoint}
again applies.

For every $A\ge1+\log\thm$, the criterion
\eqref{eq:cross} reads
\[
A-\log\thm>
\frac1{\sqrt2}\bigl(A-\log\thm+\log2\bigr),
\]
that is, $A>A_m^d$.

The non-strict cross inequalities are equivalent to the corresponding
non-strict bounds on $A$. The claims about minimality, uniqueness
and strict stability follow from Theorem~\ref{thm:cones},
Proposition~\ref{prop:uniquecone} and Proposition~\ref{prop:persistence},
since all the tensions in the stated ranges are strictly concave.
\end{proof}

The three laws agree up to terms of order $t^3|\log t|$ at small misorientation, and nevertheless they give different junctions.
\begin{remark}\label{rem:common-range}
For $m\ge4$ and every $A\ge1+\log2$, the minimal-chord law has an open family of quadruple junctions, while all the junctions of the scaled-chord law are triple. Indeed, setting $x=\thm/4\le\pi/16<1/5$, we have $\sigma_m/\varrho_m=2\cos x>1.96$ and $A-\log\varrho_m\ge1-\log\sin x>1+\log5>2.6$. Hence
\[
 \frac{g_A(\sigma_m)}{g_A(\varrho_m)}
 =2\cos x\left(1-\frac{\log(2\cos x)}{A-\log\varrho_m}\right)
 >1.96\left(1-\frac{0.7}{2.6}\right)>\sqrt2,
\]
as required by \eqref{eq:cross}.
\end{remark}

\section*{Declaration of AI usage}
The author acknowledges the use of AI tools in the preparation of this manuscript. These tools were used to revise the text, improve its exposition, and assist in checking and refining the mathematical arguments.


\begin{thebibliography}{99}
\bibitem{Amb1} L. Ambrosio, \emph{A compactness theorem for a new class of functions of bounded variation}, Boll. Un. Mat. Ital. (7) 3-B (1989), 857--881.
\bibitem{Amb2} L. Ambrosio, \emph{Existence theory for a new class of variational problems}, Arch. Rational Mech. Anal. 111 (1990), 291--322.
\bibitem{ACMM} L. Ambrosio, V. Caselles, S. Masnou and J.-M. Morel, \emph{Connected components of sets of finite perimeter and applications to image processing}, J. Eur. Math. Soc. 3 (2001), 39--92.
\bibitem{AFP} L. Ambrosio, N. Fusco and D. Pallara, \emph{Functions of bounded variation and free discontinuity problems}, Oxford University Press, 2000.
\bibitem{CKR} G. C\u{a}linescu, H. Karloff and Y. Rabani, \emph{An improved approximation algorithm for multiway cut}, J. Comput. System Sci. 60 (2000), 564--574.
\bibitem{Connelly} R. Connelly, \emph{Rigidity and energy}, Invent. Math. 66 (1982), 11--33.
\bibitem{EO} S. Esedo\={g}lu and F. Otto, \emph{Threshold dynamics for networks with arbitrary surface tensions}, Comm. Pure Appl. Math. 68 (2015), 808--864.
\bibitem{Fenchel} W. Fenchel, \emph{\"Uber Kr\"ummung und Windung geschlossener Raumkurven}, Math. Ann. 101 (1929), 238--252.
\bibitem{FGS} M. Fortuna, A. Garroni and E. Spadaro, \emph{On the Read-Shockley energy for grain boundaries in 2D polycrystals}, Comm. Pure Appl. Math. 78 (2025), 1411--1459. \href{https://doi.org/10.1002/cpa.22245}{doi:10.1002/cpa.22245}.
\bibitem{Futer} D. Futer, A. Gnepp, D. McMath, B. A. Munson, T. Ng, S.-H. Pahk and C. Yoder, \emph{Cost-minimizing networks among immiscible fluids in $\R^2$}, Pacific J. Math. 196 (2000), 395--414.
\bibitem{Kirszbraun} M. D. Kirszbraun, \emph{\"Uber die zusammenziehende und Lipschitzsche Transformationen}, Fund. Math. 22 (1934), 77--108.
\bibitem{KT} J. Kleinberg and E. Tardos, \emph{Approximation algorithms for classification problems with pairwise relationships: metric labeling and Markov random fields}, J. ACM 49 (2002), 616--639.
\bibitem{LMNS} F. Lanzara, E. Montefusco, V. Nesi and E. Spadaro, \emph{Generic configurations in 2D strongly competing systems}, Ann. Sc. Norm. Super. Pisa Cl. Sci., to appear.
\href{https://doi.org/10.2422/2036-2145.202412_011}{doi:10.2422/2036-2145.202412\_011}.
\bibitem{LL} G. Lauteri and S. Luckhaus, \emph{An energy estimate for dislocation configurations and the emergence of Cosserat-type structures in metal plasticity}, arXiv:1608.06155 (2016, revised 2017).
\bibitem{LawlorMorgan} G. Lawlor and F. Morgan, \emph{Paired calibrations applied to soap films, immiscible fluids, and surfaces or networks minimizing other norms}, Pacific J. Math. 166 (1994), 55--82.
\bibitem{Leonardi} G. P. Leonardi, \emph{Infiltrations in immiscible fluids systems}, Proc. Roy. Soc. Edinburgh Sect. A 131 (2001), 425--436.
\bibitem{Milnor} J. W. Milnor, \emph{On the total curvature of knots}, Ann. of Math. 52 (1950), 248--257.
\bibitem{Morgan} F. Morgan, \emph{Immiscible fluid clusters in $\R^2$ and $\R^3$}, Michigan Math. J. 45 (1998), 441--450.
\bibitem{RS} W. T. Read and W. Shockley, \emph{Dislocation models of crystal grain boundaries}, Phys. Rev. 78 (1950), 275--289.
\bibitem{Schoenberg} I. J. Schoenberg, \emph{Metric spaces and positive definite functions}, Trans. Amer. Math. Soc. 44 (1938), 522--536.
\bibitem{White} B. White, \emph{Existence of least-energy configurations of immiscible fluids}, J. Geom. Anal. 6 (1996), 151--161.
\end{thebibliography}
\end{document}